\pdfoutput=1
\documentclass[twoside,11pt]{article}
\usepackage[preprint]{jmlr2e}
\usepackage{lastpage}
\usepackage{amsmath,amsfonts,mathtools}
\usepackage{booktabs}
\usepackage{array}
\usepackage{microtype}
\usepackage{enumitem}
\usepackage{xcolor}
\hypersetup{colorlinks=true,linkcolor=blue,citecolor=blue,urlcolor=blue,filecolor=blue,
  pdftitle={Minimal Sharpness of Linear Networks},
  pdfauthor={Yinghao Fang, Vince D. Calhoun, Yuda Bi}}
\renewcommand{\eqref}[1]{(\ref{#1})}
\AddToHook{env/table/begin}{\setlength{\belowcaptionskip}{4pt}}
\providecommand{\qed}{\hfill\BlackBox}

\newcommand{\RR}{\mathbb{R}}
\newcommand{\cC}{\mathcal{C}}
\newcommand{\rank}{\operatorname{rank}}
\newcommand{\tr}{\operatorname{tr}}
\newcommand{\diag}{\operatorname{diag}}
\newcommand{\op}{\mathrm{op}}
\newcommand{\ip}[2]{\left\langle #1,#2\right\rangle}

\newlist{clauses}{enumerate}{1}
\setlist[clauses]{label=(\roman*),ref=\thetheorem(\roman*),
  leftmargin=*,itemsep=1pt,topsep=2pt}
\jmlrheading{}{2026}{1-\pageref{LastPage}}{}{}{}{Yinghao Fang, Vince D. Calhoun and Yuda Bi}
\ShortHeadings{Minimal Sharpness of Linear Networks}{Fang, Calhoun and Bi}
\firstpageno{1}

\begin{document}

\title{Minimal Sharpness of Linear Networks}

\author{\name Yinghao Fang \email fangyinghao@uhrs.edu.cn \\
       \addr School of Life Sciences and Health\\
       University of Health and Rehabilitation Sciences, Qingdao, China
       \AND
       \name Vince D. Calhoun \email vcalhoun@gatech.edu \\
       \addr School of Electrical and Computer Engineering\\
       Georgia Institute of Technology, Atlanta, GA, USA
       \AND
       \name Yuda Bi$^{\dagger}$ \email yudabitrends@gmail.com \\
       \addr Department of Computer Science\\
       Georgia State University\\
       25 Park Place, Suite 700, Atlanta, GA 30303, USA}
\newcommand{\authornotes}{{\renewcommand{\thefootnote}{\fnsymbol{footnote}}%
  \footnotetext[2]{Corresponding author.}}}

\maketitle
\authornotes

\begin{abstract}%
A minimum is linearly stable for gradient descent with step size \(\eta\) only if
its sharpness, the largest Hessian eigenvalue, is at most \(2/\eta\). For linear networks with input covariance
\(\Sigma_x\succ0\), least-squares solution \(M_\star\ne0\) and hidden widths at
least its rank, we prove at every depth
\(L\) the conjecture of Mulayoff and Michaeli (2020) that the least sharpness
\(S_{\min}\) over the global minima equals their lower bound:
\(S_{\min}=2L\max_{\|x\|=1}\|\Sigma_x^{1/2}x\|^{2/L}\|M_\star\Sigma_x^{1/2}x\|^{2(L-1)/L}\),
attained at an explicit global minimum. Moreover, \(2/S_{\min}\) is the supremum of
the step sizes at which gradient descent converges to a global minimum from a
positive-measure set of initializations. Every flattest minimum amplifies the
input \(\Sigma_x^{1/2}x\) of a maximizing \(x\) equally in each layer, and
unequal layer gains make a global minimum strictly sharper than the flattest ones. Gradient flow
preserves the balance of the layers, and the balanced minima share one
sharpness \(S_{\rm bal}\), which we compute. Over input covariances of
condition number \(\kappa\) and all targets, the largest ratio \(S_{\rm bal}/S_{\min}\) is
explicit: \(\sqrt\kappa\) for two layers, increasing with depth to
\((\kappa-1)/\ln\kappa\). For step sizes between \(2/S_{\rm bal}\) and
\(2/S_{\min}\), gradient descent almost never converges to a global minimum
near the balanced ones.
We also describe all flattest minima for two layers and for one output.

\end{abstract}


\section{Introduction}
\label{sec:introduction}
A minimum is linearly stable for gradient descent with step size \(\eta\) if and
only if its sharpness, the largest eigenvalue of the Hessian, is at most \(2/\eta\)
\citep{wu2018sgd,chemnitz2025characterizing}, and with large step sizes
gradient descent often trains near this limit
\citep{cohen2021gradient,damian2023self}. The least sharpness
\(S_{\min}\) over the global minima of a model therefore sets the largest
step size at which some global minimum is stable. For a linear network with wide enough
hidden layers, the global minima are the factorizations of one matrix. Sharpness
depends on the factorization, whereas the function does not
\citep{dinh2017sharp}; a natural measure of flatness of the function is the
least sharpness over its factorizations, and the factorizations that attain it
are its \emph{flattest} global minima. Deep networks share this structure, since
many parameters implement the same function; in linear networks, however,
the global minima are explicit \citep{achour2024loss}, which makes exact statements about flat minima possible
\citep{mulayoff2020unique,marion2024deep,kamber2025sharpness}.

\citet{mulayoff2020unique} bound \(S_{\min}\) from below for linear networks
of any depth and input covariance \(\Sigma_x\). For whitened inputs,
\(\Sigma_x=I\), they show that the bound is attained at balanced layers, that
a flattest minimum divides the largest gain of the network equally among its
layers, and that consecutive layers share singular vectors; they conjecture
that the bound is attained for every positive definite \(\Sigma_x\). The
general case does not reduce to whitened inputs: replacing \(x\) by
\(\Sigma_x^{-1/2}x\) and \(W_1\) by \(W_1\Sigma_x^{1/2}\) leaves the loss
unchanged, but it is not an isometry of the first layer, so it changes the
Hessian. For one output, \citet{marion2024deep} bound \(S_{\min}\) from
above and below, up to a factor that depends on the conditioning of the
inputs. For whitened inputs, \citet{kamber2025sharpness} give the sharpness
at every minimum of deep matrix factorization; with a general input covariance,
\citet{xu2026flatness} describe the minima of least Hessian trace.
Table~\ref{tab:prior} summarizes these results.

\begin{table}[t]
\centering\small
\caption{\textbf{Flattest global minima of linear networks.} \(L\): depth;
\(\Sigma_x\): input covariance; \(S_{\min}\): least sharpness over the global
minima.}
\label{tab:prior}
\begin{tabular}{@{}>{\raggedright\arraybackslash}p{3.3cm}>{\raggedright\arraybackslash}p{3.4cm}>{\raggedright\arraybackslash}p{6.9cm}@{}}
\toprule
Work & Setting & Result\\
\midrule
\citet{mulayoff2020unique} & depth \(L\), \(\Sigma_x\succ0\) & lower bound on \(S_{\min}\), attained for \(\Sigma_x=I\) with equal gains and coupled singular vectors; conjectured attained for all \(\Sigma_x\)\\
\citet{kamber2025sharpness} & matrix factorization (\(\Sigma_x=I\)) & sharpness at every minimum; a sufficient condition for flattest minima, also necessary at depth two and for scalar \(M\)\\
\citet{josz2025geometry} & matrix factorization & flat in the sense of maximal variation iff both spectral norms are \(\|M\|_{\op}^{1/2}\)\\
\citet{marion2024deep} & depth \(L\), one output & bounds on \(S_{\min}\) within a factor depending on \(\Sigma_x\); gradient flow from a small initialization reaches sharpness at most \(4\kappa(\Sigma_x)S_{\min}\)\\
\citet{yoo2025understanding} & depth \(L\), width one, one output & bounds on the sharpness of a given global minimum\\
\citet{xu2026flatness} & depth \(L\), \(\Sigma_x\succ0\) & minima of least Hessian trace; their sharpness under an alignment assumption\\
This paper & depth \(L\), \(\Sigma_x\succ0\) (\(\succeq0\) in Proposition~\ref{prop:singular}), \(M_\star\) of any rank & \(S_{\min}\) exactly, a flattest minimum and the step threshold of gradient descent (Theorems~\ref{thm:deep} and~\ref{thm:gd-step}, Proposition~\ref{prop:singular}); equal gains at every flattest minimum, and all flattest minima for \(L=2\) and for one output (Theorem~\ref{thm:gains} to Corollary~\ref{cor:two-layer}); \(S_{\rm bal}\) and its largest ratio to \(S_{\min}\) (Proposition~\ref{prop:balanced}, Theorem~\ref{thm:gap}); large step sizes avoid balanced minima (Corollary~\ref{cor:large-steps})\\
\bottomrule
\end{tabular}
\end{table}

The input covariance matters already in a two-dimensional example. For two
layers, \(\Sigma_x=\bigl[\begin{smallmatrix}2&1\\1&2\end{smallmatrix}\bigr]\)
and \(M_\star=\diag(2,1)\), the least sharpness is \(19.72\), whereas the
balanced layers \(W_1=W_2=\diag(\sqrt2,1)\) have sharpness \(21.21\)
(Section~\ref{sec:linear-networks}). At the step size \(\eta=0.1\), whose
stability limit \(2/\eta=20\) lies between the two, the flattest minima are
linearly stable and the balanced ones are not. With inputs of condition number
\(\kappa\), balanced layers can be up to \(\sqrt\kappa\) times sharper
(Theorem~\ref{thm:gap}). With anisotropic inputs, three
questions are open. What is \(S_{\min}\), and what does it imply for the
step sizes of gradient descent? What do the flattest minima look like? And
how sharp are the minima that training reaches: the balanced ones, which
gradient flow preserves, and those reached by gradient descent with a large
step size? Sections~\ref{sec:linear-networks}, \ref{sec:flattest}
and~\ref{sec:balanced} answer them in turn.

\paragraph{Minimal sharpness and the step threshold.}
We prove the conjecture of \citet{mulayoff2020unique} at every depth
(Theorem~\ref{thm:deep}). Their lower bound is a maximum over matrices; we
show that rank-one matrices attain this maximum and that an explicit global
minimum attains the bound. For a network of depth \(L\) with input covariance
\(\Sigma_x\succ0\), least-squares solution \(M_\star\) and hidden widths at
least \(\rank M_\star\),
\[
 S_{\min}=2L\max_{\|x\|=1}\|\Sigma_x^{1/2}x\|^{2/L}\,\|M_\star\Sigma_x^{1/2}x\|^{2(L-1)/L},
\]
which is also the value of a convex problem in one variable; the layer scales
of the attaining minimum depend on the input covariance.
For one output the formula closes the gap left by the bounds of
\citet{marion2024deep}. It also holds for singular input covariances, as with
fewer samples than input dimensions (Proposition~\ref{prop:singular}).
Theorem~\ref{thm:gd-step} shows that \(2/S_{\min}\) is the
supremum of the step sizes at which gradient descent converges to a global
minimum from a set of initializations of positive measure, and that for almost
every initialization from which it converges to a global minimum, the limit
has sharpness at most \(2/\eta\).

\paragraph{Flattest minima.}
A maximizing \(x\) defines an input \(\Sigma_x^{1/2}x\), which we call
critical; for whitened inputs it is a top right singular vector of
\(M_\star\). Every factorization of \(M_\star\) gives the critical input the
same total gain, but its layers may share this gain unequally.
Theorem~\ref{thm:gains} shows that unequal shares cost sharpness: relative to
\(S_{\min}\), the sharpness of a global minimum is at least the mean over the
layers of \((g/\gamma_l)^2\), where \(\gamma_l\) is the gain of layer \(l\)
and \(g\) the geometric mean of the gains. A flattest minimum therefore gives
the critical input the same gain in every layer, and its layers above the
first pass it on along singular vectors. For whitened inputs these are the
properties found by \citet{mulayoff2020unique}; for anisotropic inputs the
first layer follows a different rule, and balanced minima are in general not
flattest. For two layers, and for one output at every depth, we describe all
flattest minima (Proposition~\ref{prop:deep-flat},
Corollary~\ref{cor:two-layer}).

\paragraph{Balanced minima and large step sizes.}
Gradient flow conserves the balance of the layers
\citep{du2018algorithmic,arora2018optimization}, so a global minimum that
it reaches from a small initialization is nearly balanced; for one output,
\citet{marion2024deep} show that, under conditions on the data and the
initialization, this minimum is at most
\(4\kappa(\Sigma_x)\) times sharper than a flattest one, where
\(\kappa(\Sigma_x)\) is the condition number of \(\Sigma_x\). We compute the
sharpness \(S_{\rm bal}\) of the balanced minima at every depth and for any
number of outputs (Proposition~\ref{prop:balanced}), and the largest ratio
\(S_{\rm bal}/S_{\min}\) over inputs of condition number \(\kappa\) and all
targets: it is
\(\sqrt\kappa\) for two layers and increases with depth to
\((\kappa-1)/\ln\kappa\) (Theorem~\ref{thm:gap}). Since nearly balanced minima
are nearly as sharp as balanced ones, the minima that gradient flow reaches
from small initializations are, up to a term that vanishes with the initialization scale, at most this ratio
times sharper than a flattest one, for any number of outputs. With one output the largest ratio tends to one as the depth grows
(Corollary~\ref{cor:balanced-one}). Gradient descent with a large step
size behaves differently: each step size between \(2/S_{\rm bal}\) and
\(2/S_{\min}\) leads it to a global minimum from a set of initializations of
positive measure, but almost never to one in a neighborhood of the balanced ones.
As the step size approaches \(2/S_{\min}\), the gains of its limits on the
critical input become equal (Corollary~\ref{cor:large-steps}). For matrix
factorization, where balanced minima are flattest, large step sizes are
known to drive the factors towards balance
\citep{wang2022large,wang2025good,ghosh2025learning,beneventano2025gradient};
with anisotropic inputs balance and flatness separate, and the step size
forces flatness, not balance. Section~\ref{sec:experiments} illustrates the step
threshold and the avoidance of balanced minima numerically, also from
balanced initializations.

\section{Minimal sharpness and the step threshold}
\label{sec:linear-networks}
Consider the network \(x\mapsto W_L\cdots W_1x\) with \(L\geq2\) layers,
\(W_l\in\RR^{d_l\times d_{l-1}}\), and loss
\(\ell(W_1,\dots,W_L)=\mathbb E\|y-W_L\cdots W_1x\|^2\). Let
\(\Sigma_x=\mathbb E[xx^\top]\succ0\) be the input covariance (the second-moment
matrix; the covariance when \(\mathbb Ex=0\)) and
\(M_\star=\mathbb E[yx^\top]\Sigma_x^{-1}\ne0\) the least-squares solution, of
rank \(r\) and with thin singular value decomposition
\(M_\star=A_\star D_\star B_\star^\top\), where
\(D_\star=\diag(\sigma_1,\dots,\sigma_r)\) and
\(\sigma_1\geq\dots\geq\sigma_r>0\). The global minima
are the factorizations \(W_L\cdots W_1=M_\star\) when every hidden
width is at least \(r\), an assumption that the results below need
(Section~\ref{sec:discussion}). At a global minimum the gradient with respect to the product, the
\emph{product gradient}, vanishes, so the Hessian of \(\ell\) is the
\emph{product Hessian} \(Z\mapsto2Z\Sigma_x\) pulled back by the derivative of
\((W_1,\dots,W_L)\mapsto W_L\cdots W_1\). Write \(S_{\min}\) for the infimum of the
sharpness \(\lambda_{\max}(\nabla^2\ell)\) over the global minima, which
Theorem~\ref{thm:deep} shows is attained; the global minima of sharpness
\(S_{\min}\) are the \emph{flattest}. We mark quantities
fixed by the data with \(\star\), as in \(M_\star\), and solutions of the
optimization problems below with \(*\), as in \(u_*\).

\begin{theorem}[Minimal sharpness of linear networks]
\label{thm:deep}
Let \(L\geq2\), \(\Sigma_x\succ0\), \(M_\star\ne0\), and let every hidden
width be at least \(r=\rank M_\star\). Put
\(N_\star=\Sigma_x^{1/2}M_\star^\top M_\star\Sigma_x^{1/2}\). Then
\begin{equation}
 \begin{aligned}
 S_{\min}
 &=2L\max_{\|x\|=1}\|\Sigma_x^{1/2}x\|^{2/L}\,\|M_\star\Sigma_x^{1/2}x\|^{2(L-1)/L}\\
 &=2\min_{u>0}\lambda_{\max}\bigl(u\Sigma_x+(L-1)u^{-1/(L-1)}N_\star\bigr).
 \end{aligned}
 \label{eq:deep}
\end{equation}
\begin{clauses}
\item\label{thm:deep-lower} Every global minimum has sharpness at least the
first expression in \eqref{eq:deep}.
\item\label{thm:deep-attained} If \(u_*\) minimizes the second expression,
then \(W_1=u_*^{-1/2}D_\star B_\star^\top\), \(W_l=u_*^{1/(2L-2)}I_r\) for
\(1<l<L\) and \(W_L=u_*^{1/(2L-2)}A_\star\), padded with zeros to the hidden
widths, form a global minimum whose sharpness equals \(S_{\min}\).
\end{clauses}
\end{theorem}

\paragraph{Relation to the conjecture.}
\citet[Section~5]{mulayoff2020unique} prove
\(S_{\min}\geq\max_{\|Z\|_F=1}\nu(Z)\) with
\(\nu(Z)=2L\|(Z\Sigma_x^{1/2}M_\star^\top)^{L-1}Z\Sigma_x^{1/2}\|_{\op}^{2/L}\),
and note that the maximization over \(Z\) has no closed form in general. On
rank-one arguments \(Z=vx^\top\), maximizing \(\nu\) over the unit vector \(v\)
gives the function maximized in the first expression of \eqref{eq:deep}.
\hyperref[thm:deep-lower]{Part~(i)} therefore also follows from their bound,
and with \hyperref[thm:deep-attained]{part~(ii)} the bound gives
\(S_{\min}\leq\max_{\|Z\|_F=1}\nu(Z)\leq S_{\min}\). This proves their
conjecture, with the maximum attained at a rank-one argument.

\paragraph{Proof idea.}
For \hyperref[thm:deep-lower]{part~(i)}, the proof (Appendix~\ref{app:deep-proof}) tests the Hessian
with rank-one matrices \(vx^\top\). For \hyperref[thm:deep-attained]{part~(ii)}, the largest eigenvalue of the Hessian at the
stated minimum reduces to that of the \(d_0\times d_0\) matrix in
\eqref{eq:deep}. The two
expressions in \eqref{eq:deep} are equal by a minimax argument in \(u\): at
the minimizing \(u\), the derivative in \(u\) of the quadratic form
\(x^\top(u\Sigma_x+(L-1)u^{-1/(L-1)}N_\star)x\) is nonpositive at one unit
vector of the top eigenspace of the matrix and nonnegative at another (Danskin's theorem),
hence zero at some unit vector \(x\) of that eigenspace, and this \(x\)
attains the first expression. For \(L=2\) this equality also follows from an
identity for two quadratic forms of
\citet[Theorem~3.4, Proposition~3.6]{yuan2021semidefinite}.

We write \(h(u)\) for the largest eigenvalue in \eqref{eq:deep}, so that
\(S_{\min}=2\min_{u>0}h(u)\). This function is convex and has a unique
minimizer \(u_*\) (Lemma~\ref{lem:scalar}), so \(S_{\min}\) and \(u_*\) are
found by a convex search in one variable; \(u_*\) sets the scales of the
layers in Theorem~\ref{thm:deep-attained}, and at every flattest minimum the
layers above the first together amplify the critical input of
Section~\ref{sec:flattest} by \(u_*^{1/2}\) (Theorem~\ref{thm:gains}).

\paragraph{Effect of the input covariance.}
For \(\Sigma_x=I\), \eqref{eq:deep} gives the value \(2L\|M_\star\|_{\op}^{2-2/L}\) of \citet{mulayoff2020unique}, attained at
\emph{balanced} minima, where \(W_{l+1}^\top W_{l+1}=W_lW_l^\top\) for all \(l\),
so that all layers have the same spectral norm. For anisotropic inputs the
layers of the flattest minimum of Theorem~\ref{thm:deep-attained} have the
spectral norms \(\|M_\star\|_{\op}u_*^{-1/2}\) for the first and
\(u_*^{1/(2L-2)}\) for the others, which differ unless
\(u_*=\|M_\star\|_{\op}^{2(L-1)/L}\), the value for \(\Sigma_x=I\). When they
differ, this minimum is not balanced, and balanced minima can be sharper. For
\(\Sigma_x=\bigl[\begin{smallmatrix}2&1\\1&2\end{smallmatrix}\bigr]\) and
\(M_\star=\diag(2,1)\) at \(L=2\), \(S_{\min}=19.72\), while a balanced
minimum \(W_1=W_2=\diag(\sqrt2,1)\) has sharpness \(21.21\).

\paragraph{Single-output regression.}
For the architecture \(x\mapsto p^\top W_L\cdots W_1x\) of
\citet{marion2024deep}, with a fixed vector \(p\ne0\) and least-squares
coefficient \(w_\star\ne0\), the same argument gives
\begin{equation}
 S_{\min}=2L\|p\|^{2/L}\max_{\|x\|=1}\|\Sigma_x^{1/2}x\|^{2/L}
 \,|w_\star^\top\Sigma_x^{1/2}x|^{2(L-1)/L}
 \label{eq:deep-mc}
\end{equation}
(Appendix~\ref{app:deep-proof}). This value lies between the upper and lower
bounds of \citet[Theorem~2]{marion2024deep}, who also study the minimum
reached by gradient flow.

\paragraph{Step threshold of gradient descent.}
By the stability criterion of Section~\ref{sec:introduction}, \(2/S_{\min}\)
is the largest step size at which some global minimum is linearly stable.
Theorem~\ref{thm:gd-step} turns this into a statement about convergence.
\begin{theorem}[Step threshold of gradient descent]
\label{thm:gd-step}
In the setting of Theorem~\ref{thm:deep}, let gradient descent
\(\theta_{t+1}=\theta_t-\eta\nabla\ell(\theta_t)\) run on
\(\theta=(W_1,\dots,W_L)\).
\begin{clauses}
\item\label{thm:gd-step-below} If \(0<\eta<2/S_{\min}\), every global minimum of
sharpness below \(2/\eta\), such as that of
Theorem~\ref{thm:deep-attained}, has a neighborhood from which
the iterates converge to a global minimum.
\item\label{thm:gd-step-above} For every \(\eta>0\), the initializations from
which the iterates converge to a global minimum of sharpness above \(2/\eta\)
form a Lebesgue null set. If \(\eta>2/S_{\min}\), every global minimum has
sharpness above \(2/\eta\).
\end{clauses}
\end{theorem}
Thus \(2/S_{\min}\) is the supremum of the step sizes at which gradient descent
converges to a global minimum from a set of initializations of positive
measure; we call it the step threshold of gradient descent.
\hyperref[thm:gd-step-below]{Part~(i)} is local, and the theorem leaves open
the step size \(2/S_{\min}\) itself,
where the flattest minima have sharpness exactly \(2/\eta\).
\hyperref[thm:gd-step-below]{Part~(i)} follows from the \L{}ojasiewicz inequality as in
\citet{absil2005convergence}; \hyperref[thm:gd-step-above]{part~(ii)} is the
instability result of \citet[Theorem~1]{ahn2022understanding}
\citep[see also][]{chemnitz2025characterizing}: for linear networks we verify
its assumption that preimages of null sets under the step map are null, and a
cone argument removes its assumption that \(1/\eta\) is not a Hessian
eigenvalue at the minima (Appendix~\ref{app:gd-step-proof}). For stochastic
gradient descent with noiseless labels, \(y=M_\star x\), and independent
samples at each step, sample gradients vanish at the global minima and the mean of the linearized iterates is
\((I-\eta\nabla^2\ell)^t\) times the initial perturbation, so for
\(\eta>2/S_{\min}\) no global minimum is mean-square stable either
\citep{wu2018sgd,mulayoff2024exact}.

\paragraph{Singular input covariance.}
With fewer samples than input dimensions the empirical covariance is
singular, and the least-squares solution is not unique.
Theorem~\ref{thm:deep} extends to this case with the solution of minimal
norm.
\begin{proposition}[Singular input covariance]
\label{prop:singular}
Let \(\Sigma_x\succeq0\), let
\(M_\star=\mathbb E[yx^\top]\Sigma_x^{\dagger}\ne0\) with the pseudoinverse
\(\Sigma_x^{\dagger}\), and let every hidden width be at least
\(\rank M_\star\). The global minima are the points with
\(W_L\cdots W_1\Sigma_x=M_\star\Sigma_x\). Both expressions in
\eqref{eq:deep} equal the least sharpness over them, the factors of
Theorem~\ref{thm:deep-attained} attain it, and Theorem~\ref{thm:gd-step}
holds with this value of \(S_{\min}\).
\end{proposition}
The product \(W_L\cdots W_1\) is now fixed only on the range of
\(\Sigma_x\), which is all that the two expressions involve
(Appendix~\ref{app:singular-proof}). The remaining results assume
\(\Sigma_x\succ0\).

\section{Flattest minima}
\label{sec:flattest}
Theorem~\ref{thm:deep} exhibits one flattest minimum; this section describes
what all of them share, and all of them for two layers and for one output. For whitened inputs,
\citet[Theorems~2 and~3]{mulayoff2020unique} show that a flattest minimum
divides the largest gain of \(M_\star\) equally among its layers, and that
consecutive layers share a singular vector along the path of the input with
that gain. Theorem~\ref{thm:gains} extends the first property to every input
covariance and the second to the layers above the first; the input that
matters then need not be a singular vector of \(M_\star\).

Write \(W_{>l}=W_L\cdots W_{l+1}\) and \(W_{<l}=W_{l-1}\cdots W_1\), with
\(W_{>L}=I\) and \(W_{<1}=I\). Let \(x_*\) be a maximizer of the first
expression in \eqref{eq:deep}. We call \(\xi_*=\Sigma_x^{1/2}x_*\) a
\emph{critical input}: among the inputs \(\xi\) with
\(\xi^\top\Sigma_x^{-1}\xi=1\) it maximizes
\(\|\xi\|^{2/L}\|M_\star\xi\|^{2(L-1)/L}\), and for \(\Sigma_x=I\) it is a top
right singular vector of \(M_\star\). The maximizers \(x_*\) are the unit
vectors \(x\) in the top eigenspace of the matrix in \eqref{eq:deep} at
\(u=u_*\) with \(x^\top\Sigma_xx=u_*^{-L/(L-1)}x^\top N_\star x\)
(Appendix~\ref{app:gains-proof}); if the top eigenvalue is simple, \(x_*\) is
its unit eigenvector, up to sign. At a global minimum, layer \(l\)
receives the signal \(z_l=W_{<l}\xi_*\), which is nonzero because
\(M_\star\xi_*\ne0\), and multiplies its norm by the
\emph{gain}
\[
 \gamma_l=\frac{\|W_lz_l\|}{\|z_l\|},\qquad 1\leq l\leq L.
\]
The gains multiply to \(\|M_\star\xi_*\|/\|\xi_*\|\), the gain of the whole
network, which is the same at every global minimum. Let
\(g=(\|M_\star\xi_*\|/\|\xi_*\|)^{1/L}\) be their geometric mean.

\begin{theorem}[Gains on a critical input]
\label{thm:gains}
In the setting of Theorem~\ref{thm:deep}, let \(\xi_*\) be a critical input,
with gains \(\gamma_l\) and geometric mean \(g\).
\begin{clauses}
\item\label{thm:gains-all} Every global minimum satisfies
\begin{equation}
 \frac{\lambda_{\max}(\nabla^2\ell)}{S_{\min}}
 \geq\frac1L\sum_{l=1}^L\Bigl(\frac g{\gamma_l}\Bigr)^2\geq1,
 \label{eq:gains}
\end{equation}
and the second inequality is strict unless \(\gamma_1=\dots=\gamma_L=g\).
\item\label{thm:gains-u} \(g^{2(L-1)}=u_*\); in particular \(g\) is the same
for every critical input.
\item\label{thm:gains-flat} At a flattest minimum, \(\gamma_l=g\) for every
\(l\). Moreover \(W_l^\top W_lz_l=g^2z_l\) for \(2\leq l\leq L\), so that
\(z_l\) and \(W_lz_l\) are a right and a left singular vector of \(W_l\)
with singular value \(g\). The first layer satisfies
\(W_1^\top W_1\xi_*=g^{-2(L-1)}M_\star^\top M_\star\xi_*\).
\end{clauses}
\end{theorem}
The proof (Appendix~\ref{app:gains-proof}) follows the inequalities behind
Theorem~\ref{thm:deep-lower} and their cases of equality.

\paragraph{Sharpness and unequal gains.}
The network amplifies \(\xi_*\) by \(g^L\) however \(M_\star\) is factored.
\hyperref[thm:gains-all]{Part~(i)} says that sharpness penalizes an uneven
share of this gain among the layers: relative to \(S_{\min}\), the sharpness is at
least the arithmetic mean of the numbers \((g/\gamma_l)^2\), whose geometric
mean is one. A flattest minimum therefore amplifies the critical input by
the same factor \(g\) in every layer. Equal gains do not suffice, because the
layers can be uneven on other inputs: for \(L=2\), \(\Sigma_x=I\) and
\(M_\star=\diag(1,1/2)\), the factors \(W_1=\diag(1,t)\) and
\(W_2=\diag(1,1/(2t))\) with \(t>1\) give the critical input \(e_1\) the
gains \(\gamma_1=\gamma_2=g=1\), but by Corollary~\ref{cor:two-layer} their
sharpness is \(2(1+t^2)>4=S_{\min}\). Since the numbers \((g/\gamma_l)^2\)
multiply to one, \eqref{eq:gains} also bounds each gain separately,
\begin{equation}
 \Bigl(\frac g{\gamma_l}\Bigr)^2+(L-1)\Bigl(\frac{\gamma_l}g\Bigr)^{2/(L-1)}
 \leq L\,\frac{\lambda_{\max}(\nabla^2\ell)}{S_{\min}},\qquad 1\leq l\leq L,
 \label{eq:gain-band}
\end{equation}
where the left-hand side is at least \(L\), with equality only at
\(\gamma_l=g\). A global minimum of sharpness \((1+\varepsilon)S_{\min}\)
thus has \(|\gamma_l/g-1|\leq\sqrt{(L-1)\varepsilon/2}+O(\varepsilon)\) for
every \(l\).

\paragraph{The path of the critical input.}
By \hyperref[thm:gains-u]{parts~(ii)} and~\hyperref[thm:gains-flat]{(iii)},
at a flattest minimum the layers above the first together amplify the signal
by \(g^{L-1}\), so the minimizer \(u_*\) of the convex problem in
\eqref{eq:deep} is the square of their joint gain. The signal passes through
these layers along singular vectors, the left singular vector of one layer being
the right singular vector of the next. The minimum of
Theorem~\ref{thm:deep-attained}, whose layers above the first are \(g\)
times a partial isometry, is the simplest example. For \(\Sigma_x=I\),
\(\xi_*\) is a top right singular vector of \(M_\star\),
\(g=\|M_\star\|_{\op}^{1/L}\), and the identity for the first layer reads
\(W_1^\top W_1\xi_*=g^2\xi_*\): all layers follow the same rule, which is the
description of \citet{mulayoff2020unique}.

\paragraph{Anisotropic inputs.}
For anisotropic inputs the first layer can be the exception, and \(\xi_*\)
need not be a right singular vector of \(M_\star\). A balanced minimum gives
each right singular vector of \(M_\star\) the same gain in every layer; on an
input \(\xi\) with \(M_\star\xi\ne0\) that is not a right singular vector, its
gains are nondecreasing in \(l\) and not all equal
(Appendix~\ref{app:gains-proof}). If \(\xi_*\) is not a right singular vector
of \(M_\star\), the balanced minima are therefore not flattest, by
\hyperref[thm:gains-flat]{part~(iii)}. In the example of
Section~\ref{sec:linear-networks}, \(\xi_*\) is proportional to
\((0.79,0.61)\), \(g=1.304\), and the balanced minima have the gains
\(1.277\) in the first layer and \(1.331\) in the second.

\paragraph{Flattest minima with one output.}
The conditions of Theorem~\ref{thm:gains-flat} are necessary for a minimum
to be flattest. Proposition~\ref{prop:deep-flat} gives a
sufficient condition for a global minimum to be flattest; with one output it
is also necessary.
\begin{proposition}[A criterion for flattest minima]
\label{prop:deep-flat}
In the setting of Theorem~\ref{thm:deep}, let \(\lambda_*=S_{\min}/2\). Every global
minimum satisfies
\begin{equation}
 \lambda_{\max}(\nabla^2\ell)\leq2\lambda_{\max}\Bigl(\sum_{l=1}^L\|W_{>l}\|_{\op}^2\,
 \Sigma_x^{1/2}W_{<l}^\top W_{<l}\Sigma_x^{1/2}\Bigr),
 \label{eq:deep-flat}
\end{equation}
so a global minimum is flattest if the matrix in \eqref{eq:deep-flat} is
\(\preceq\lambda_*I\). With one output, \eqref{eq:deep-flat} is an equality, and a
global minimum is flattest if and only if \(\|W_{>l}\|_{\op}^2=u_*^{(L-l)/(L-1)}\) for
\(1\leq l<L\) and
\(\sum_{l=2}^Lu_*^{(L-l)/(L-1)}\Sigma_x^{1/2}W_{<l}^\top W_{<l}\Sigma_x^{1/2}
\preceq\lambda_*I-u_*\Sigma_x\).
\end{proposition}
For \(L=2\), \eqref{eq:deep-flat} is an equality for any number of outputs, and
the conditions are those of Corollary~\ref{cor:two-layer}. For
\(\Sigma_x=I\) the matrix in \eqref{eq:deep-flat} is at most
\(\sum_l\|W_{>l}\|_{\op}^2\|W_{<l}\|_{\op}^2\) times \(I\), so the sufficient
condition holds whenever
\(\|W_{>l}\|_{\op}\|W_{<l}\|_{\op}=\|M_\star\|_{\op}^{(L-1)/L}\) for every \(l\),
the condition of \citet{kamber2025sharpness}. For several outputs and
\(L\geq3\) not even the weaker condition of Proposition~\ref{prop:deep-flat}
is necessary (Appendix~\ref{app:deep-flat-proof}).

\paragraph{Flattest minima with two layers.}
For two layers the sharpness of every global minimum is explicit, and so is
the condition for a global minimum to be flattest, for any number of outputs.
\begin{corollary}[Flattest minima of two-layer linear networks]
\label{cor:two-layer}
Let \(L=2\), \(\Sigma_x\succ0\), \(M_\star\ne0\), and let the hidden width be
at least \(\rank M_\star\). At every global minimum,
\[
 \lambda_{\max}(\nabla^2\ell)
 =2\lambda_{\max}\bigl(\|W_2\|_{\op}^2\Sigma_x
   +\Sigma_x^{1/2}W_1^\top W_1\Sigma_x^{1/2}\bigr),
\]
and, with \(\lambda_*=S_{\min}/2\), a global minimum is flattest if and only if
\begin{equation}
 \|W_2\|_{\op}^2=u_*\qquad\text{and}\qquad
 \Sigma_x^{1/2}W_1^\top W_1\Sigma_x^{1/2}\preceq\lambda_*I-u_*\Sigma_x.
 \label{eq:two-layer-flattest}
\end{equation}
\end{corollary}
The proof is in Appendix~\ref{app:two-layer-proof}. The first formula is the
Kronecker form known for linear networks
\citep{kamber2025sharpness,xu2026flatness}. For
\(\Sigma_x=I\), \eqref{eq:two-layer-flattest} says
\(\|W_2\|_{\op}^2=\|W_1\|_{\op}^2=\|M_\star\|_{\op}\), the spectral-norm balance
that characterizes the flattest minima of matrix factorization
\citep{kamber2025sharpness} and its flat minima in the sense of
\citet{josz2025geometry}; balanced layers are flattest.

\section{Balanced minima and large step sizes}
\label{sec:balanced}
Gradient flow conserves the differences
\(W_{l+1}^\top W_{l+1}-W_lW_l^\top\)
\citep{du2018algorithmic,arora2018optimization}, so a global minimum that
it reaches has the differences of its initialization: it is balanced if the
initialization is, and nearly balanced if the initialization is small. For one output,
\citet[Corollary~2]{marion2024deep} show that, under their conditions on the
data and the initialization, the minimum reached from a small initialization
has sharpness at most
\(4\kappa(\Sigma_x)S_{\min}\),
with \(\kappa(\Sigma_x)=\lambda_{\max}(\Sigma_x)/\lambda_{\min}(\Sigma_x)\)
the condition number of the inputs. Proposition~\ref{prop:balanced} gives
the sharpness of the balanced minima at every depth and for any number of
outputs, and decides when they are flattest; Theorem~\ref{thm:gap} gives the
largest ratio of this sharpness to \(S_{\min}\).

\begin{proposition}[Sharpness of balanced minima]
\label{prop:balanced}
In the setting of Theorem~\ref{thm:deep}, all balanced global minima have
the same sharpness \(S_{\rm bal}\). Let
\[
 K_{\rm bal}=\Sigma_x^{1/2}\Bigl(\,\sum_{l=1}^{L}\sigma_1^{2(L-l)/L}
 (M_\star^\top M_\star)^{(l-1)/L}\Bigr)\Sigma_x^{1/2},
\]
where \((M_\star^\top M_\star)^0=I\).
\begin{clauses}
\item\label{prop:balanced-value} \(S_{\rm bal}=2\lambda_{\max}(K_{\rm bal})\).
\item\label{prop:balanced-bounds}
\(2L\sigma_1^{2-2/L}\lambda_{\min}(\Sigma_x)\leq S_{\min}\leq S_{\rm bal}
\leq2L\sigma_1^{2-2/L}\lambda_{\max}(\Sigma_x)\); hence
\(S_{\rm bal}\leq\kappa(\Sigma_x)\,S_{\min}\).
\item\label{prop:balanced-flat} \(S_{\rm bal}=S_{\min}\) if and only if
\(K_{\rm bal}\) has a top eigenvector that is both an eigenvector of
\(\Sigma_x\) and a top right singular vector of \(M_\star\). This is the case
when a top right singular vector of \(M_\star\) is a top eigenvector of
\(\Sigma_x\).
\end{clauses}
\end{proposition}
For \(\Sigma_x=I\) the two bounds in
\hyperref[prop:balanced-bounds]{part~(ii)} coincide with the value
\(2L\|M_\star\|_{\op}^{2-2/L}\) of whitened inputs. By \hyperref[prop:balanced-flat]{part~(iii)}, balanced minima are
flattest only if a direction that \(M_\star\) amplifies most is a
principal axis of the inputs; otherwise \(S_{\rm bal}>S_{\min}\).

\paragraph{The largest gap.}
The factor \(\kappa(\Sigma_x)\) of \hyperref[prop:balanced-bounds]{part~(ii)} holds at
any depth and width but is not attained: the exact worst case is
smaller and depends on the depth.
\begin{theorem}[The largest gap between balanced and flattest minima]
\label{thm:gap}
In the setting of Theorem~\ref{thm:deep}, let \(\kappa=\kappa(\Sigma_x)>1\) and
\[
 R_L(\kappa)=\Bigl(\frac{\kappa-1}{(L-1)\bigl(1-\kappa^{-1/(L-1)}\bigr)}\Bigr)^{(L-1)/L}.
\]
Then \(S_{\rm bal}\leq R_L(\kappa)\,S_{\min}\), with equality for
\(\Sigma_x=\diag(1,\kappa)\) and \(M_\star=\diag(1,\kappa^{-L/(2L-2)})\). The
ratio \(R_L(\kappa)\) increases with \(L\), from \(R_2(\kappa)=\sqrt\kappa\) to
the limit \((\kappa-1)/\ln\kappa\).
\end{theorem}
The proof (Appendix~\ref{app:balanced-proof}) bounds \(S_{\rm bal}\) through
the concavity of \(t\mapsto\sum_{j<L}t^{j/L}\) and \(S_{\min}\) through two
test vectors, which reduces the worst case to a problem in two scalars. The
worst case is taken over all inputs of condition number \(\kappa\) and all
targets; the target that attains it has rank two and depends on \(L\), so
for a fixed pair \((\Sigma_x,M_\star)\) the ratio \(S_{\rm bal}/S_{\min}\) need
not grow with depth. In the
extremal pair the direction that \(M_\star\) amplifies most is the direction
of least variance of the inputs, the opposite of the alignment that makes
balanced minima flattest. For \(\kappa=30\) the largest ratio is \(5.5\) for
two layers and \(6.8\) for three, and it tends to \(8.5\); in general
\(R_L(\kappa)\leq\kappa^{(L-1)/L}<\kappa\).

Nearly balanced minima are nearly as sharp as balanced ones. Global minima
with \(\|W_{l+1}^\top W_{l+1}-W_lW_l^\top\|_{\op}\leq\delta\) for all \(l\) have
layers of squared spectral norm at most
\(\|M_\star\|_{\op}^{2/L}+2(L-1)\delta\), so they form a compact set, and
their sharpness tends to \(S_{\rm bal}\) uniformly as \(\delta\to0\)
(Appendix~\ref{app:balanced-proof}). A global minimum that gradient flow
reaches from an initialization of scale \(\varepsilon\) inherits an imbalance
of order \(\varepsilon^2\), so its sharpness is at most
\(R_L(\kappa)S_{\min}+o(1)\) as \(\varepsilon\to0\), for any number of
outputs, compared with \(4\kappa(\Sigma_x)S_{\min}\) for one output above.

\paragraph{One output.}
With one output the sharpness of the balanced minima is \(2h(u)\) at the
fixed value \(u=\|M_\star\|_{\op}^{2(L-1)/L}\), and the gap to \(S_{\min}\) can
be bounded and, in one family, computed.
\begin{corollary}[Balanced minima with one output]
\label{cor:balanced-one}
In the setting of Theorem~\ref{thm:deep}, let \(M_\star=w_\star^\top\) with
\(w_\star\in\RR^{d_0}\), \(\hat w=w_\star/\|w_\star\|\) and
\(a=\hat w^\top\Sigma_x\hat w\).
\begin{clauses}
\item\label{cor:balanced-one-bound}
\(S_{\rm bal}=2\|w_\star\|^{2-2/L}\lambda_{\max}\bigl(\Sigma_x
+(L-1)\Sigma_x^{1/2}\hat w\hat w^\top\Sigma_x^{1/2}\bigr)\), and
\[
 \frac{S_{\rm bal}}{S_{\min}}\leq1+\frac1L\Bigl(\frac{\lambda_{\max}(\Sigma_x)}a-1\Bigr).
\]
\item\label{cor:balanced-one-exact} Let \(d_0\geq2\), let \(\Sigma_x\hat w=s\hat w\), and let
\(\Lambda'\) be the largest eigenvalue of \(\Sigma_x\) on the orthogonal
complement of \(\hat w\). The balanced minima are flattest if and only if
\(\Lambda'\leq Ls\); otherwise
\[
 \frac{S_{\rm bal}}{S_{\min}}=\Bigl(\frac{\Lambda'/s-1}{L-1}\Bigr)^{(L-1)/L}.
\]
\end{clauses}
\end{corollary}
\hyperref[cor:balanced-one-bound]{Part~(i)} uses the lower bound
\(S_{\min}\geq2L\|w_\star\|^{2-2/L}a\) of
\citet[Theorem~2]{marion2024deep}. Since \(a\geq\lambda_{\min}(\Sigma_x)\),
the ratio is at most \(1+(\kappa(\Sigma_x)-1)/L\): with one output, depth
closes the gap between balanced and flattest minima.
\hyperref[cor:balanced-one-exact]{Part~(ii)} shows that, at a fixed depth, the
ratio grows without bound with the conditioning. When \(w_\star\) lies along the direction of least
variance of the inputs, \(\Lambda'/s=\kappa(\Sigma_x)\); the balanced minima
are then flattest for \(L\geq\kappa(\Sigma_x)\), and for smaller depths
they are \(((\kappa(\Sigma_x)-1)/(L-1))^{(L-1)/L}\) times sharper,
\(\sqrt{\kappa(\Sigma_x)-1}\) for two layers. With several outputs, depth
does not close the gap: the largest ratio of Theorem~\ref{thm:gap} increases
with depth. The proofs are in Appendix~\ref{app:balanced-proof}.

\paragraph{Large step sizes.}
For step sizes above \(2/S_{\rm bal}\) the balanced minima are linearly
unstable, and Theorem~\ref{thm:gd-step} shows what this means for gradient
descent.
\begin{corollary}[Large step sizes avoid balanced minima]
\label{cor:large-steps}
In the setting of Theorem~\ref{thm:gd-step}:
\begin{clauses}
\item\label{cor:large-steps-limit} For almost every initialization from which
the iterates converge to a global minimum \(\theta_\infty\),
\(S_{\min}\leq\lambda_{\max}(\nabla^2\ell(\theta_\infty))\leq2/\eta\), and the
gains of \(\theta_\infty\) on a critical input satisfy
\(\frac1L\sum_{l}(g/\gamma_l)^2\leq2/(\eta S_{\min})\).
\item\label{cor:large-steps-balanced} If \(2/S_{\rm bal}<\eta<2/S_{\min}\),
the iterates converge to a global minimum from a set of initializations of
positive measure, but only from a null set to one of sharpness above
\(2/\eta\); such minima form a neighborhood of the balanced ones among the
global minima.
\item\label{cor:large-steps-norm} Let \(L=2\) or \(d_L=1\). Every global
minimum satisfies \(\lambda_{\max}(\nabla^2\ell)\geq2h(\|W_L\cdots W_2\|_{\op}^2)\).
Hence the limits in \hyperref[cor:large-steps-limit]{part~(i)} satisfy
\(h(\|W_L\cdots W_2\|_{\op}^2)\leq1/\eta\).
\end{clauses}
\end{corollary}
Since \(h\) is convex with the unique minimizer \(u_*\),
\hyperref[cor:large-steps-norm]{part~(iii)} confines the squared norm
\(\|W_L\cdots W_2\|_{\op}^2\) of the limit to an interval around \(u_*\) that
shrinks to \(u_*\) as \(\eta\) increases to \(2/S_{\min}\); at balanced minima
it equals \(\|M_\star\|_{\op}^{2(L-1)/L}\)
(Appendix~\ref{app:balanced-proof}). Part~(iii) needs \(L=2\) or one output:
for \(\Sigma_x=I\), \(M_\star=\diag(1,3/20)\) and the global minimum
\(W_1=\diag(1,1/10)\), \(W_2=\diag(1,3)\), \(W_3=\diag(1,1/2)\), the sharpness
is \(7\), below \(2h(\|W_3W_2\|_{\op}^2)=43/6\). In the example of Section~\ref{sec:linear-networks}, each step size
between \(2/21.21\) and \(2/19.72\) leads gradient descent to a global minimum
from a set of positive measure, but almost never to one in a neighborhood of
the balanced ones.

As \(\eta\) increases to \(2/S_{\min}\), the bound on the gains in
\hyperref[cor:large-steps-limit]{part~(i)} decreases to one, and by
\eqref{eq:gain-band} every gain of the limit approaches \(g\): near the
threshold, almost every initialization from which gradient descent converges
leads to a minimum whose layers share the gain on the critical input almost
equally. By
Proposition~\ref{prop:balanced-flat}, the interval of step sizes in
\hyperref[cor:large-steps-balanced]{part~(ii)} is empty only if a top right
singular vector of \(M_\star\) is an eigenvector of \(\Sigma_x\), and by
Theorem~\ref{thm:gap} the threshold \(2/S_{\min}\) can be up to
\(R_L(\kappa(\Sigma_x))\) times the largest step size at which the balanced
minima are linearly stable, \(\sqrt{\kappa(\Sigma_x)}\) times for two
layers.

\section{Numerical illustration}
\label{sec:experiments}
\begin{figure}[t]
 \centering
 \includegraphics[width=\linewidth]{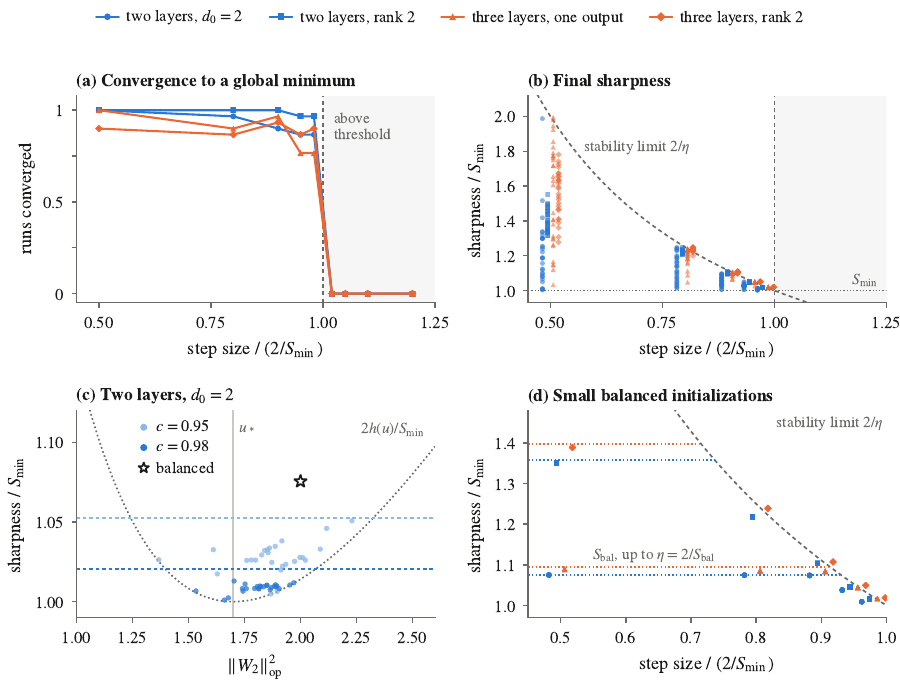}
 \caption{\textbf{At the step sizes tested, most runs converge to a global
 minimum below \(2/S_{\min}\) and none above it, and once the balanced minima
 are unstable the runs avoid them.} Linear networks with anisotropic inputs; blue: two
 layers, orange: three layers; shaded: step sizes above \(2/S_{\min}\).
 \textbf{(a)}--\textbf{(c)} 30 Gaussian initializations per network and step size.
 \textbf{(a)} Fraction of runs that meet the convergence criterion.
 \textbf{(b)} Sharpness of the final iterates relative to \(S_{\min}\) of
 Theorem~\ref{thm:deep}, with the stability limit \(2/\eta\) (dashed).
 \textbf{(c)} The two-layer example: every global minimum lies on or above
 the dotted curve (Corollary~\ref{cor:large-steps-norm}), the final iterates lie below the
 stability limits \(2/\eta\) (dashed) for \(\eta=c\cdot2/S_{\min}\), and the
 balanced minimum (star) above them. \textbf{(d)} Final sharpness from ten
 small balanced initializations per network and step size; dotted: \(S_{\rm bal}\) of each
 network, up to the step size \(2/S_{\rm bal}\) at which it meets the
 stability limit (dashed).}
 \label{fig:gd-threshold}
\end{figure}
We run gradient descent on the population loss
\(\tr((M-M_\star)\Sigma_x(M-M_\star)^\top)\) of four networks with anisotropic
inputs: the two-layer example of Section~\ref{sec:linear-networks}; a
two-layer network with \(d_0=5\), \(\Sigma_x\) of condition number 30 and a
rank-two \(M_\star\in\RR^{3\times5}\); and three-layer networks with the same
\(\Sigma_x\), one with one output and one with this \(M_\star\). For step sizes
\(\eta=c\cdot2/S_{\min}\), \(0.5\leq c\leq1.2\), we start from 30 Gaussian
initializations and count a run as converged when the loss falls below
\(10^{-12}\) times its initial value within \(10^5\) iterations and stays below
it for 2000 more, and evaluate the final iterate of each converged run
(Appendix~\ref{app:gd-threshold-protocol}).

For \(c\leq0.98\), 77\%--100\% of the runs converge; up to 7 of 30 diverge,
and up to 4 have not reached the tolerance within the budget. For
\(c\geq1.02\), none converges
(Figure~\ref{fig:gd-threshold}a), so on this grid the transition lies between
\(c=0.98\) and \(c=1.02\), whereas a threshold computed from the balanced
factorization of \(M_\star\) would be 7\%--28\% smaller. Every final iterate
has sharpness at most \(2/\eta\), as Corollary~\ref{cor:large-steps-limit}
requires of the limits (Figure~\ref{fig:gd-threshold}b); at \(c=0.98\) this leaves about 2\% above
\(S_{\min}\), so near the threshold the runs end at nearly
flattest global minima. For the three networks of
Corollary~\ref{cor:large-steps-norm}, the squared norm
\(\|W_L\cdots W_2\|_{\op}^2\) of the final iterates at \(c=0.98\) is 0.85--1.17 times \(u_*\), against
1.18--1.97 at the balanced minima; Figure~\ref{fig:gd-threshold}c shows the example
of Section~\ref{sec:linear-networks}.

Gaussian initializations are not balanced. Small balanced
initializations, from which gradient flow stays balanced, form a null set,
which Corollary~\ref{cor:large-steps-balanced} does not cover;
Figure~\ref{fig:gd-threshold}(d) tests whether gradient descent avoids the
balanced minima from them as well. Below \(2/S_{\rm bal}\), every run ends
nearly balanced, with sharpness within 1.1\% of \(S_{\rm bal}\);
above \(2/S_{\rm bal}\), every run ends at an unbalanced minimum whose
sharpness is within 2.6\% below \(2/\eta\), close to the stability limit as in
the minimalist example of \citet{zhu2023understanding}.

\begin{figure}[t]
 \centering
 \includegraphics[width=\linewidth]{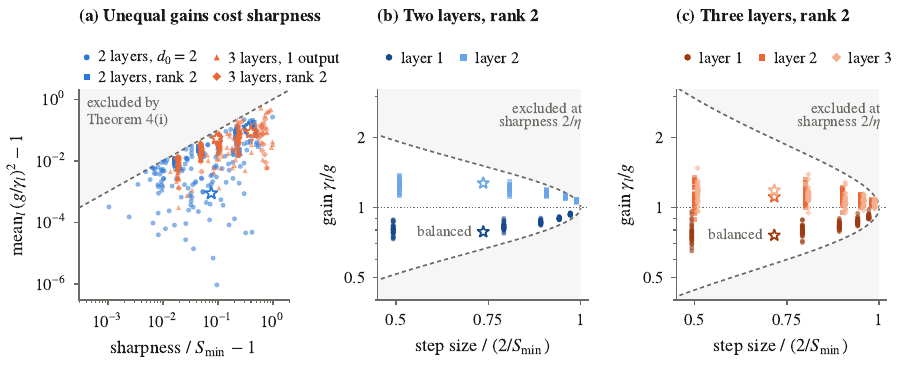}
 \caption{\textbf{Near the step threshold, the layers of the final iterates
 have nearly equal gains on the critical input.} The final iterates of
 Figure~\ref{fig:gd-threshold}(b); stars: balanced minima. \textbf{(a)} At every
 final iterate the mean of \((g/\gamma_l)^2\) is at most the sharpness relative to
 \(S_{\min}\) (Theorem~\ref{thm:gains-all}; dashed: equality).
 \textbf{(b)}, \textbf{(c)} Gains of the layers relative to \(g\) for the two
 networks with \(d_0=5\) and \(M_\star\) of rank two; shaded: gains that
 \eqref{eq:gain-band} excludes at minima of sharpness at most \(2/\eta\).
 The balanced minimum is drawn at the step size \(2/S_{\rm bal}\), the
 largest at which it can be linearly stable.}
 \label{fig:gd-gains}
\end{figure}
Figure~\ref{fig:gd-gains} shows the gains, on the critical input, of the
final iterates from Gaussian initializations. All 552 satisfy the inequality of
Theorem~\ref{thm:gains-all} (Figure~\ref{fig:gd-gains}a), and as \(c\)
increases their gains approach \(g\). For the three networks with
\(d_0=5\), the median over the runs of the largest deviation of a gain from
\(g\) falls from 24\%--26\% at \(c=0.5\), about as much as at the balanced
minima, to 6\%--10\% at \(c=0.98\), where every gain lies in the interval
that \eqref{eq:gain-band} allows (Figure~\ref{fig:gd-gains}b,c). In the
two-layer example the gains of the balanced minimum are within 2.1\% of
\(g\), although it is 7.6\% sharper than a flattest minimum: nearly equal gains on
the critical input need not make a minimum nearly flattest.

\section{Related work}
\label{sec:related}
\paragraph{Flat minima of linear networks.}
Minimum sharpness \citep{ibayashi2021minimum} and normalized and adaptive sharpness
\citep{tsuzuku2020normalized,kwon2021asam,andriushchenko2023modern} are
measures of flatness that are invariant to rescalings of the parameters.
Table~\ref{tab:prior} in Section~\ref{sec:introduction} compares the
results on the flattest minima of linear networks. For linear networks with a general input covariance,
\citet[Lemma~4]{xu2026flatness} give the trace-minimal factorization;
flatness measured by the Hessian trace is also studied for deep matrix
factorization and low-rank recovery \citep{gatmiry2023inductive,ding2024flat}.
At balanced weights, \citet{singh2026hessian} bound the Gauss--Newton
spectrum of linear networks and compute it exactly for isotropic inputs;
Proposition~\ref{prop:balanced} gives the sharpness of the balanced global
minima for every positive definite input covariance.

\paragraph{Stability and the choice of minima.}
Linear stability restricts the minima that gradient
descent and its stochastic version can reach \citep{wu2018sgd}; through the
product of the first layer with the input, flatness controls how the learned
function varies with the input \citep{ma2021linear}. Stability also shapes
the learned function: with larger step sizes, shallow ReLU networks learn smoother
predictors \citep{mulayoff2021implicit,nacson2023implicit}, and diagonal
linear networks can move from a kernel regime to sparse predictors
\citep{nacson2022implicit}. For scalar networks, \citet{kreisler2023gradient}
show that gradient descent monotonically decreases the sharpness of the
minimum that gradient flow would reach from its current iterate. In linear
networks with \(\Sigma_x\succ0\) every global minimum implements the same function, so stability
selects among factorizations of one matrix
(Corollary~\ref{cor:large-steps}).

\paragraph{Balanced minima and large step sizes.}
For matrix factorization, which corresponds to \(\Sigma_x=I\), large step sizes drive
the factors towards balance through edge-of-stability and catapult dynamics
\citep{wang2022large,wang2025good,ghosh2025learning,beneventano2025gradient},
and sharpness-aware minimization drives scale-invariant problems towards
balancedness \citep{li2024bar}.

\section{Discussion and open questions}
\label{sec:discussion}
The minimal sharpness of linear networks is explicit at every depth and for
every input covariance and sets the step threshold of
gradient descent (Theorems~\ref{thm:deep} and~\ref{thm:gd-step}, Proposition~\ref{prop:singular}).
Every flattest minimum divides the gain on a critical input equally among
its layers (Theorem~\ref{thm:gains}). Input anisotropy separates two implicit
biases that coincide for whitened inputs: gradient flow keeps the balance of
its initialization, whereas near the step threshold almost every initialization
from which gradient descent converges leads to a nearly flattest minimum;
Theorem~\ref{thm:gap} gives the largest ratio of the sharpness of balanced to
flattest minima. Corollary~\ref{cor:two-layer} and
Proposition~\ref{prop:deep-flat} describe all flattest minima for two layers
and for one output; for several outputs and \(L\geq3\) the conditions
of Theorem~\ref{thm:gains} are necessary, and a complete description remains
open, as for whitened inputs \citep{kamber2025sharpness}. Whether gradient descent below the threshold converges from random
initializations with high probability, as observed in
Section~\ref{sec:experiments}, is also open.

The assumption on the hidden widths cannot be dropped. When a hidden width
is below \(\rank M_\star\), the global minima factor a best approximation of
\(M_\star\) of lower rank in the norm \(Z\mapsto\|Z\Sigma_x^{1/2}\|_F\); at these factorizations
the product gradient does not vanish, and the Hessian is no longer the
pullback of the product Hessian. For the example of
Section~\ref{sec:linear-networks} with hidden width one, these factorizations
form a one-parameter family, over which numerical minimization gives the
least sharpness \(19.76\), whereas \eqref{eq:deep} evaluated at the best
approximation of rank one gives \(19.68\). Nonlinear networks are not covered, nor is
training beyond the step threshold, where no global
minimum is stable and the runs of Section~\ref{sec:experiments} oscillate or
diverge.

\section*{Data and code availability}
The supplementary material contains the source code and the numerical records
from which Figures~\ref{fig:gd-threshold} and~\ref{fig:gd-gains} are generated, with
instructions and the software versions used. Appendix~\ref{app:gd-threshold-protocol}
specifies the protocol, and the checks in the supplementary material
recompute the floating-point comparisons within stated tolerances.

\acks{This work received no funding. The authors declare no competing interests. Large language models (Claude, Anthropic) were used to organize the manuscript, write code, and derive and check proofs; the authors checked every result and take full responsibility for the content.}

\medskip
\appendix
\section{Proofs}
\label{app:proofs}
Write \(W_{>l}=W_L\cdots W_{l+1}\) and \(W_{<l}=W_{l-1}\cdots W_1\), with
\(W_{>L}=I\) and \(W_{<1}=I\). At a global minimum the product gradient
vanishes, so the Hessian is the pullback \(J^*\cC J\) of \(\cC(Z)=2Z\Sigma_x\) by
\(J(X_1,\dots,X_L)=\sum_lW_{>l}X_lW_{<l}\).

\begin{lemma}[Sharpness of a global minimum]
\label{lem:product-operator}
At every global minimum, \(\lambda_{\max}(\nabla^2\ell)\) is the largest
eigenvalue of
\[
 \mathcal A(Z)=2\sum_{l=1}^LW_{>l}W_{>l}^\top Z\,\Sigma_x^{1/2}W_{<l}^\top W_{<l}\Sigma_x^{1/2}.
\]
\end{lemma}
\begin{proof}
With \(\cC^{1/2}(Z)=\sqrt2\,Z\Sigma_x^{1/2}\) and \(\mathcal B=\cC^{1/2}J\), the
Hessian is \(\mathcal B^*\mathcal B\). Since
\(J^*(Z)=(W_{>l}^\top ZW_{<l}^\top)_{l}\), \(\mathcal A=\mathcal B\mathcal B^*\),
and the two operators have the same nonzero eigenvalues.
\end{proof}

For a unit vector \(x\) put
\(h_x(u)=ux^\top\Sigma_xx+(L-1)u^{-1/(L-1)}x^\top N_\star x\) and
\(\mathcal G(u)=u\Sigma_x+(L-1)u^{-1/(L-1)}N_\star\), so that
\(h(u)=\lambda_{\max}(\mathcal G(u))=\max_{\|x\|=1}h_x(u)\) is the function of
Section~\ref{sec:linear-networks}.
\begin{lemma}[The scalar problem]
\label{lem:scalar}
The function \(h\) is convex and has a unique minimizer \(u_*\). Some unit
vector \(x\) in the top eigenspace of \(\mathcal G(u_*)\) satisfies
\(h_x'(u_*)=0\), and
\begin{equation}
 \min_{u>0}h(u)=\max_{\|x\|=1}\inf_{u>0}h_x(u)
 =L\max_{\|x\|=1}(x^\top\Sigma_xx)^{1/L}(x^\top N_\star x)^{(L-1)/L}.
 \label{eq:minimax}
\end{equation}
\end{lemma}
\begin{proof}
Each \(h_x\) is strictly convex, or strictly increasing when
\(x^\top N_\star x=0\). Their supremum \(h\) is convex; \(h(u)\to\infty\) as
\(u\to\infty\) and, because \(N_\star\ne0\), as \(u\to0\). If \(h\) were minimal
on an interval, a maximizing \(x\) at an interior point \(u_0\) would give a
function \(h_x\leq h\) with a local maximum at \(u_0\), which neither kind has.
Hence the minimizer \(u_*\) is unique. Let \(\mathcal X_*\) be the top
eigenspace of \(\mathcal G(u_*)\). By Danskin's theorem, which applies because
the unit sphere is compact and \(h_x(u)\) is continuous in \((x,u)\) and
continuously differentiable in \(u\), the right and the left
derivative of \(h\) at \(u_*\) are the largest and the smallest value of
\(h_x'(u_*)=x^\top(\Sigma_x-u_*^{-L/(L-1)}N_\star)x\) over the unit vectors of
\(\mathcal X_*\); since \(u_*\) minimizes \(h\), the first is nonnegative and the
second nonpositive. This quadratic form therefore vanishes at some unit
\(x\in\mathcal X_*\): the unit sphere of \(\mathcal X_*\) is connected if
\(\dim\mathcal X_*\geq2\), and consists of \(\pm x\) otherwise. For this \(x\),
\(h(u_*)=h_x(u_*)=\min_uh_x(u)\), while \(h(u)\geq h_x(u)\) for every unit \(x\)
and every \(u\). Thus \(\min_uh(u)=\max_{\|x\|=1}\inf_uh_x(u)\), and
\(\inf_uh_x(u)=L(x^\top\Sigma_xx)^{1/L}(x^\top N_\star x)^{(L-1)/L}\), attained
at \(u^{L/(L-1)}=x^\top N_\star x/x^\top\Sigma_xx\) when \(x^\top N_\star x>0\).
\end{proof}

\subsection{Proof of Theorem~\ref{thm:deep}}
\label{app:deep-proof}
\paragraph{(i)}
For unit \(v\) and \(x\), Lemma~\ref{lem:product-operator} and \(Z=vx^\top\) give
\[
 \lambda_{\max}(\nabla^2\ell)\geq\ip{Z}{\mathcal A(Z)}=2\sum_l\|r_l\|^2\|z_l\|^2
\]
with \(r_l=W_{>l}^\top v\) and \(z_l=W_{<l}\Sigma_x^{1/2}x\). Since
\(z_{l+1}=W_lz_l\) and \(W_{>l}W_lW_{<l}=M_\star\),
\(r_l^\top z_{l+1}=v^\top M_\star\Sigma_x^{1/2}x=:c\) for \(l<L\), so
\[
 \prod_{l=1}^L\|r_l\|\,\|z_l\|=\|r_L\|\,\|z_1\|\prod_{l=1}^{L-1}\|r_l\|\,\|z_{l+1}\|
 \geq\|\Sigma_x^{1/2}x\|\,|c|^{L-1},
\]
using \(r_L=v\). The arithmetic--geometric mean inequality gives
\(\sum_l\|r_l\|^2\|z_l\|^2\geq L\|\Sigma_x^{1/2}x\|^{2/L}|c|^{2(L-1)/L}\), and
the maximum of \(|c|\) over unit \(v\) is \(\|M_\star\Sigma_x^{1/2}x\|\). For
\(Z=vx^\top\),
\((Z\Sigma_x^{1/2}M_\star^\top)^{L-1}Z\Sigma_x^{1/2}=c^{L-1}vx^\top\Sigma_x^{1/2}\),
so \(\nu(Z)=2L\|\Sigma_x^{1/2}x\|^{2/L}|c|^{2(L-1)/L}\), the same bound.

\paragraph{(ii)}
Let \(u=u_*\) and \(\alpha=u^{1/(2L-2)}\), so \(\alpha^{L-1}=u^{1/2}\) and the
stated factors multiply to \(M_\star\). For \(l<L\),
\(W_{>l}W_{>l}^\top=\alpha^{2(L-l)}A_\star A_\star^\top\), and for \(l\geq2\),
\(W_{<l}^\top W_{<l}=\alpha^{2(l-2)}u^{-1}M_\star^\top M_\star\). The coefficients
multiply to \(u^{-1/(L-1)}\) for every \(l\geq2\), while
\(W_{>1}W_{>1}^\top=uA_\star A_\star^\top\) and \(W_{<1}=I\). Hence
\[
 \tfrac12\mathcal A(Z)=A_\star A_\star^\top Z\bigl(u\Sigma_x+(L-2)u^{-1/(L-1)}N_\star\bigr)
 +Z\,u^{-1/(L-1)}N_\star .
\]
On the matrices \(Z=A_\star Y\) this acts as \(Y\mapsto Y\mathcal G(u)\), and on
the matrices with \(A_\star^\top Z=0\) as \(Z\mapsto Zu^{-1/(L-1)}N_\star\), whose
eigenvalues do not exceed those of \(\mathcal G(u)\). The sharpness of this
minimum is therefore \(2h(u_*)=2\min_uh(u)\). By \eqref{eq:minimax} and
\(x^\top N_\star x=\|M_\star\Sigma_x^{1/2}x\|^2\), it equals the bound of
\hyperref[thm:deep-lower]{part~(i)}, and the two expressions in \eqref{eq:deep}
agree.

\paragraph{The architecture with a fixed output vector.}
For \(x\mapsto p^\top W_L\cdots W_1x\), the same computation with
\(W_{>l}\) replaced by \(p^\top W_L\cdots W_{l+1}\) and \(r_L=p\) gives the lower bound
\(2L\|p\|^{2/L}\max_x\|\Sigma_x^{1/2}x\|^{2/L}|w_\star^\top\Sigma_x^{1/2}x|^{2(L-1)/L}\),
and the minimum of \hyperref[thm:deep-attained]{part~(ii)} for the rank-one matrix \(w_\star^\top/\|p\|\),
with its last layer multiplied by \(p/\|p\|\), attains it; this is
\eqref{eq:deep-mc}. \qed

\subsection{Proof of Theorem~\ref{thm:gd-step}}
\label{app:gd-step-proof}
Write \(\ell_*=\min\ell\), \(\mathcal M\) for the set of global minima,
\(H(\theta)=\nabla^2\ell(\theta)\) and \(\psi(\theta)=\theta-\eta\nabla\ell(\theta)\) for the step map.
At every \(\bar\theta\in\mathcal M\), \(H(\bar\theta)\succeq0\) and
\(\lambda_{\max}(H(\bar\theta))\geq S_{\min}\) by Theorem~\ref{thm:deep}.

\paragraph{(i)}
Let \(\bar\theta\in\mathcal M\) with \(\|H(\bar\theta)\|_{\op}=\lambda_{\max}(H(\bar\theta))<2/\eta\).
Since \(\ell\) is a polynomial, the \L{}ojasiewicz inequality
\citep{lojasiewicz1963propriete} and continuity of \(H\) give \(\rho>0\),
\(C>0\) and \(\alpha\in(0,1/2]\) with \((\ell(\theta)-\ell_*)^{1-\alpha}\leq
C\|\nabla\ell(\theta)\|\) and \(\|H(\theta)\|_{\op}\leq\Lambda<2/\eta\) for
\(\|\theta-\bar\theta\|\leq\rho\). Choose \(\rho_1\leq\rho/3\) with
\(\eta\|\nabla\ell\|\leq\rho/3\) on the ball of radius \(\rho_1\). If
\(\|\theta_t-\bar\theta\|\leq\rho_1\), the segment from \(\theta_t\) to
\(\theta_{t+1}\) lies in the ball of radius \(\rho\), and Taylor's theorem gives
\(\ell(\theta_{t+1})\leq\ell(\theta_t)-c\|\nabla\ell(\theta_t)\|^2\) with
\(c=\eta(1-\eta\Lambda/2)>0\). With \(f_t=\ell(\theta_t)-\ell_*\), concavity of
\(s\mapsto s^\alpha\) then gives
\[
 f_t^\alpha-f_{t+1}^\alpha\geq\alpha f_t^{\alpha-1}(f_t-f_{t+1})
 \geq\frac{\alpha c}{C}\|\nabla\ell(\theta_t)\|=\frac{\alpha c}{C\eta}\|\theta_{t+1}-\theta_t\|
\]
when \(f_t>0\); when \(f_t=0\) the iterates stay at \(\theta_t\in\mathcal M\). Let
\(\|\theta_0-\bar\theta\|<\rho_1/2\) and \(C\eta f_0^\alpha/(\alpha c)<\rho_1/2\),
an open condition satisfied at \(\bar\theta\). Summing, by induction every
\(\theta_t\) stays within \(\rho_1\) of \(\bar\theta\), the iterates have finite
length and converge to some \(\theta_\infty\) with
\(\nabla\ell(\theta_\infty)=0\), and the \L{}ojasiewicz inequality gives
\(\ell(\theta_\infty)=\ell_*\), as in \citet{absil2005convergence}.

\paragraph{(ii)}
\emph{Preimages of null sets are null.} The polynomial \(\det D\psi=\det(I-\eta
H)\) is not identically zero. By the proof of Theorem~\ref{thm:deep-attained}, the
factors stated there with any \(u>0\) in place of \(u_*\) form a global minimum.
Apart from zero, its Hessian has the eigenvalues of
\(2(u\Sigma_x+(L-1)u^{-1/(L-1)}N_\star)\), which are at least
\(2u\lambda_{\min}(\Sigma_x)\), and those of \(2u^{-1/(L-1)}N_\star\), which are at
most \(2u^{-1/(L-1)}\lambda_{\max}(N_\star)\); for large \(u\) none equals
\(1/\eta\). So the zero set \(\mathcal Z\) of \(\det D\psi\) is null. Countably many open sets
\(\mathcal O_j\) on which \(\psi\) is a diffeomorphism cover the complement of \(\mathcal Z\), so for a
null set \(\mathcal N\), \(\psi^{-1}(\mathcal N)\subseteq\mathcal Z\cup\bigcup_j(\psi|_{\mathcal O_j})^{-1}(\mathcal N)\) is null, and by
induction so is every \(\psi^{-t}(\mathcal N)\).

\emph{Local instability.} Let
\(\mathcal M_\eta=\{\theta\in\mathcal M:\lambda_{\max}(H(\theta))>2/\eta\}\);
for \(\eta>2/S_{\min}\), \(\mathcal M_\eta=\mathcal M\) by Theorem~\ref{thm:deep}.
Let \(\bar\theta\in\mathcal M_\eta\), let \(\Pi\ne0\) be the
orthogonal projection onto the eigenvectors of \(H(\bar\theta)\) with eigenvalue
above \(2/\eta\), and
\(\Pi^\perp=I-\Pi\). On the range of \(\Pi\), \(D\psi(\bar\theta)=I-\eta H(\bar\theta)\) has
eigenvalues of modulus at least some \(\mu>1\), and on that of \(\Pi^\perp\)
eigenvalues in \([-1,1]\). Fix \(\varepsilon>0\) with \(\mu\geq1+4\varepsilon\) and
\(r>0\) with \(\|D\psi(\theta)-D\psi(\bar\theta)\|_{\op}\leq\varepsilon\) on \(B=B(\bar\theta,r)\).
For \(x,y\in B\) with \(v=x-y\) and \(\|\Pi v\|\geq\|\Pi^\perp v\|\), writing
\(\psi(x)-\psi(y)=\int_0^1D\psi(y+sv)\,v\,ds\) gives \(\|\Pi(\psi(x)-\psi(y))\|\geq(\mu-2\varepsilon)
\|\Pi v\|\geq(1+2\varepsilon)\|\Pi v\|\geq\|\Pi^\perp(\psi(x)-\psi(y))\|\): the cone is
preserved and its \(\Pi\)-component grows by the factor \(\mu-2\varepsilon>1\) per
step.

\emph{The stable set is null.} If the orbits of distinct \(x,y\) stay in \(B\), then
\(\|\Pi(x-y)\|<\|\Pi^\perp(x-y)\|\), so the set \(\mathcal S(\bar\theta,r)\) of points whose
orbits stay in \(B\) is the graph of a \(1\)-Lipschitz map on a subset of the
range of \(\Pi^\perp\), a proper subspace, and it is null.

\emph{Conclusion.} By the Lindel\"of property, countably many balls
\(B(\theta_j,r_j/2)\) with \(\theta_j\in\mathcal M_\eta\) and \(r_j\) as above
cover \(\mathcal M_\eta\). If \(\theta_t\to\theta_\infty\in\mathcal M_\eta\), then
\(\theta_\infty\in B(\theta_j,r_j/2)\) for some \(j\), and \(\theta_t\in
B(\theta_j,r_j)\) for all \(t\geq t_0\); hence
\(\theta_0\in\psi^{-t_0}(\mathcal S(\theta_j,r_j))\). The initializations whose iterates
converge to a point of \(\mathcal M_\eta\) thus lie in the countable union of the null sets
\(\psi^{-t}(\mathcal S(\theta_j,r_j))\). \qed

\subsection{Proof of Proposition~\ref{prop:singular}}
\label{app:singular-proof}
For \(n\) in the kernel of \(\Sigma_x\), \(\mathbb E(n^\top x)^2=0\), so
\(\mathbb E[yx^\top]n=0\). Hence \(\mathbb E[yx^\top]=M_\star\Sigma_x\), the rows
of \(M_\star\) lie in the range of \(\Sigma_x\), and
\(\mathbb E\|y-Mx\|^2-\tr\bigl((M-M_\star)\Sigma_x(M-M_\star)^\top\bigr)\) does not
depend on \(M\). The loss is therefore minimal exactly when
\(M\Sigma_x=M_\star\Sigma_x\); such \(M\) has rank at least \(\rank M_\star\),
and \(M=M_\star\) is one. At a global minimum the product gradient
\(2(W_L\cdots W_1-M_\star)\Sigma_x\) vanishes, so
Lemma~\ref{lem:product-operator} holds, and
\(W_L\cdots W_1\Sigma_x^{1/2}=M_\star\Sigma_x^{1/2}\).

\emph{Theorem~\ref{thm:deep}.} The proof of
\hyperref[thm:deep-lower]{part~(i)} uses the product only through
\[
 r_l^\top z_{l+1}=v^\top W_L\cdots W_1\Sigma_x^{1/2}x=v^\top M_\star\Sigma_x^{1/2}x,
\]
and that of \hyperref[thm:deep-attained]{part~(ii)} is a computation at
factors whose product is \(M_\star\). In Lemma~\ref{lem:scalar},
\(h(u)\to\infty\) as \(u\to\infty\) because \(\Sigma_x\ne0\), and as \(u\to0\)
because \(N_\star\ne0\). The functions \(h_x\) with \(\Sigma_x^{1/2}x=0\) vanish
identically; they are nowhere maximal, since \(h>0\), and the proof applies
to the others.

\emph{Theorem~\ref{thm:gd-step}.} \hyperref[thm:gd-step-below]{Part~(i)} and
the instability argument of \hyperref[thm:gd-step-above]{part~(ii)} do not
involve \(\Sigma_x\). In the proof that preimages of null sets are
null, \(\mathcal G(u)\) vanishes on the
kernel of \(\Sigma_x\) and maps its range to itself, so the nonzero
eigenvalues of \(2\mathcal G(u)\) are at least \(2u\) times the smallest
positive eigenvalue of \(\Sigma_x\). \qed

\subsection{Proof of Theorem~\ref{thm:gains}}
\label{app:gains-proof}
Let \(c=\|M_\star\xi_*\|\), which is positive because the maximum in
\eqref{eq:deep} is, and \(v_*=M_\star\xi_*/c\). At a global minimum put
\(r_l=W_{>l}^\top v_*\) and \(z_l=W_{<l}\xi_*\) for \(1\leq l\leq L\), and
\(z_{L+1}=M_\star\xi_*\). Then \(z_{l+1}=W_lz_l\), no \(z_l\) vanishes,
\(\gamma_l=\|z_{l+1}\|/\|z_l\|\), the gains multiply to
\(c/\|\xi_*\|=g^L\), and
\(S_{\min}=2L\|\xi_*\|^{2/L}c^{2(L-1)/L}=2Lc^2/g^2\).

\paragraph{(i)}
Since \(W_{>l}W_lW_{<l}=M_\star\), \(r_l^\top z_{l+1}=v_*^\top M_\star\xi_*=c\)
for \(1\leq l\leq L\), so \(\|r_l\|\geq c/\|z_{l+1}\|\) by the
Cauchy--Schwarz inequality. With \(Z=v_*x_*^\top\), of unit Frobenius norm,
Lemma~\ref{lem:product-operator} gives
\begin{equation}
 \lambda_{\max}(\nabla^2\ell)\geq\ip{Z}{\mathcal A(Z)}
 =2\sum_{l=1}^L\|r_l\|^2\|z_l\|^2
 \geq2c^2\sum_{l=1}^L\gamma_l^{-2}
 =\frac{S_{\min}}L\sum_{l=1}^L\Bigl(\frac g{\gamma_l}\Bigr)^2.
 \label{eq:gain-chain}
\end{equation}
The numbers \((g/\gamma_l)^2\) multiply to one, so by the
arithmetic--geometric mean inequality their sum is at least \(L\), with
equality only if all of them equal one. The same inequality for the
\(L-1\) numbers other than \(s=(g/\gamma_l)^2\), whose product is \(1/s\),
gives \(\sum_{j}(g/\gamma_j)^2\geq s+(L-1)s^{-1/(L-1)}\), which is
\eqref{eq:gain-band}.

\paragraph{(ii)}
By \eqref{eq:minimax},
\(\min_uh_{x_*}(u)=L(x_*^\top\Sigma_xx_*)^{1/L}(x_*^\top N_\star x_*)^{(L-1)/L}
=h(u_*)\geq h_{x_*}(u_*)\geq\min_uh_{x_*}(u)\). So \(x_*\) is a top eigenvector of
\(\mathcal G(u_*)\), and \(u_*\) minimizes the strictly convex function
\(h_{x_*}\), whose minimizer satisfies
\(u^{L/(L-1)}=x_*^\top N_\star x_*/x_*^\top\Sigma_xx_*=c^2/\|\xi_*\|^2=g^{2L}\).
Conversely, a unit vector \(x\) of the top eigenspace of \(\mathcal G(u_*)\)
with \(h_x'(u_*)=x^\top(\Sigma_x-u_*^{-L/(L-1)}N_\star)x=0\) has
\(\min_uh_x(u)=h_x(u_*)=h(u_*)\), so by \eqref{eq:minimax} it maximizes the
first expression in \eqref{eq:deep}.

\paragraph{(iii)}
At a flattest minimum the left-hand side of \eqref{eq:gain-chain} equals
\(S_{\min}\), so both inequalities are equalities. Hence \(\gamma_l=g\) for
every \(l\), and \(r_l=(c/\|z_{l+1}\|^2)z_{l+1}\) for \(1\leq l\leq L\). For
\(l\geq2\), \(W_l^\top r_l=r_{l-1}\) reads
\((c/\|z_{l+1}\|^2)W_l^\top W_lz_l=(c/\|z_l\|^2)z_l\), that is,
\(W_l^\top W_lz_l=\gamma_l^2z_l=g^2z_l\). For \(l=1\),
\(W_1^\top r_1=M_\star^\top v_*\) reads
\((c/\|z_2\|^2)W_1^\top W_1\xi_*=M_\star^\top M_\star\xi_*/c\), and
\(\|z_2\|^2/c^2=g^2\|\xi_*\|^2/c^2=g^{-2(L-1)}\).

\paragraph{Gains at balanced minima.}
At a balanced global minimum,
\((W_l\cdots W_1)^\top(W_l\cdots W_1)=(M_\star^\top M_\star)^{l/L}\)
(Appendix~\ref{app:balanced-proof}). Let the input \(\xi\) have the
coefficients \(c_i\) on right singular vectors of \(M_\star\) with singular
values \(\sigma_i>0\), and the component \(n\) in the kernel of \(M_\star\).
With \(F(l)=\sum_ic_i^2\sigma_i^{2l/L}\), \(\|z_{l+1}\|^2=F(l)\) for
\(l\geq1\) and \(\|z_1\|^2=F(0)+\|n\|^2\). The Cauchy--Schwarz inequality
gives \(F(l)^2\leq F(l-1)F(l+1)\), so \(\gamma_l^2=\|z_{l+1}\|^2/\|z_l\|^2\) is
nondecreasing in \(l\). The gains are all equal only if \(n=0\) and the
\(\sigma_i\) with \(c_i\ne0\) coincide, that is, if \(\xi\) is a right
singular vector of \(M_\star\). \qed

\subsection{Proof of Proposition~\ref{prop:deep-flat}}
\label{app:deep-flat-proof}
With the operator \(\mathcal A\) of Lemma~\ref{lem:product-operator} and
\(K=\sum_l\|W_{>l}\|_{\op}^2\Sigma_x^{1/2}W_{<l}^\top W_{<l}\Sigma_x^{1/2}\),
\(W_{>l}W_{>l}^\top\preceq\|W_{>l}\|_{\op}^2I\) gives
\(\ip{Z}{\mathcal A(Z)}\leq2\tr(ZKZ^\top)\leq2\lambda_{\max}(K)\|Z\|_F^2\), which is
\eqref{eq:deep-flat}. With one output \(W_{>l}W_{>l}^\top=\|W_{>l}\|^2\) is a scalar, so
\(\mathcal A(Z)=2ZK\) and equality holds; for \(L=2\), equality is the first
statement of Corollary~\ref{cor:two-layer}.

\emph{One output.} Let \(M_\star=w_\star^\top\) and \(a_l=\|W_{>l}\|^2\), so
\(a_L=1\). For \(l\geq2\), \(W_{>l-1}W_{<l}=w_\star^\top\) and the Cauchy--Schwarz
inequality give \(W_{<l}^\top W_{<l}\succeq w_\star w_\star^\top/a_{l-1}\), hence
\(K\succeq a_1\Sigma_x+sN_\star\) with \(s=\sum_{l=2}^La_l/a_{l-1}\geq
(L-1)a_1^{-1/(L-1)}\) by the arithmetic--geometric mean inequality, the ratios
multiplying to \(1/a_1\). At a flattest minimum,
\(\lambda_*=\lambda_{\max}(K)\geq\lambda_{\max}(a_1\Sigma_x+sN_\star)\geq h(a_1)\geq
\lambda_*\), so \(a_1=u_*\), the unique minimizer of \(h\)
(Lemma~\ref{lem:scalar}). The same lemma gives a
unit \(x\) in the top eigenspace of \(u_*\Sigma_x+s_*N_\star\),
\(s_*=(L-1)u_*^{-1/(L-1)}\), with \(h_x'(u_*)=0\), hence \(x^\top N_\star x>0\);
so \(\lambda_{\max}(u_*\Sigma_x+sN_\star)\geq\lambda_*+(s-s_*)x^\top N_\star x\)
forces \(s=s_*\). Equality in the arithmetic--geometric mean inequality makes
every ratio \(a_l/a_{l-1}\) equal to \(u_*^{-1/(L-1)}\), that is,
\(a_l=u_*^{(L-l)/(L-1)}\), and then \(\lambda_{\max}(K)\leq\lambda_*\) is the stated
inequality. Conversely, the conditions give \(\lambda_{\max}(K)\leq\lambda_*\),
and with \eqref{eq:deep-flat} the minimum is flattest.

\emph{Several outputs.} Let \(\Sigma_x=I\), \(M_\star=\diag(1,1/10)\), \(L=3\),
\(W_1=\diag(1,5/18)\), \(W_2=\diag(1,3/10)\) and \(W_3=\diag(1,6/5)\). All
products are diagonal, and \(\mathcal A\) is diagonal on the matrix units
\(E_{ik}\) with eigenvalues \(2\sum_l(W_{>l}W_{>l}^\top)_{ii}(W_{<l}^\top W_{<l})_{kk}\), of
which the largest, \(6=S_{\min}\), belongs to \(E_{11}\). The minimum is
flattest, but the matrix in \eqref{eq:deep-flat} has largest eigenvalue
\(1+36/25+1>3=\lambda_*\).

\subsection{Proof of Corollary~\ref{cor:two-layer}}
\label{app:two-layer-proof}
For \(L=2\), Lemma~\ref{lem:product-operator} gives the sharpness of a global
minimum as the largest eigenvalue of
\(Z\mapsto2\bigl[W_2W_2^\top Z\Sigma_x+Z\Sigma_x^{1/2}W_1^\top W_1\Sigma_x^{1/2}\bigr]\).
For an eigenvector \(y\) of \(W_2W_2^\top\) with eigenvalue \(\beta\), the
subspace \(\{yz^\top\}\) is invariant, and the operator acts on it as
\(z\mapsto2(\beta\Sigma_x+\Sigma_x^{1/2}W_1^\top W_1\Sigma_x^{1/2})z\). These
subspaces span \(\RR^{d_2\times d_0}\), and
\(\lambda_{\max}(\beta\Sigma_x+\Sigma_x^{1/2}W_1^\top W_1\Sigma_x^{1/2})\)
increases with \(\beta\) because \(\Sigma_x\succ0\); the largest eigenvalue of
\(W_2W_2^\top\) is \(\|W_2\|_{\op}^2\). This gives the first formula. Put
\(u=\|W_2\|_{\op}^2\). Since
\(M_\star^\top M_\star=W_1^\top W_2^\top W_2W_1\preceq uW_1^\top W_1\),
\[
 \tfrac12\lambda_{\max}(\nabla^2\ell)\geq\lambda_{\max}(u\Sigma_x+u^{-1}N_\star)=h(u)
 \geq h(u_*)=\lambda_*.
\]
If \eqref{eq:two-layer-flattest} holds, then
\(\tfrac12\lambda_{\max}(\nabla^2\ell)=\lambda_{\max}(u_*\Sigma_x+\Sigma_x^{1/2}W_1^\top W_1\Sigma_x^{1/2})\leq\lambda_*\),
so the minimum is flattest. Conversely, at a flattest minimum the displayed
chain holds with equality; the minimizer \(u_*\) is unique
(Lemma~\ref{lem:scalar}), so
\(u=u_*\), and \(\lambda_{\max}(u_*\Sigma_x+\Sigma_x^{1/2}W_1^\top W_1\Sigma_x^{1/2})=\lambda_*\)
is the second condition. \qed

\subsection{Proofs of Proposition~\ref{prop:balanced}, Theorem~\ref{thm:gap} and Corollary~\ref{cor:balanced-one}}
\label{app:balanced-proof}
\emph{Balanced minima form one orbit.} Let \(\theta=(W_1,\dots,W_L)\) be a balanced global
minimum, \(G_l=W_l^\top W_l\), \(F_l=W_lW_l^\top\), so that \(F_l=G_{l+1}\), and
write \(W_l=V_lG_l^{1/2}=F_l^{1/2}V_l\) with a partial isometry \(V_l\) from
\(\operatorname{range}G_l\) onto \(\operatorname{range}F_l\). Then
\(G_{l+1}^{1/2}=F_l^{1/2}=V_lG_l^{1/2}V_l^\top
=(V_l\cdots V_1)G_1^{1/2}(V_l\cdots V_1)^\top\), and induction gives
\(W_l\cdots W_1=V_l\cdots V_1G_1^{l/2}\), where \(V_l\cdots V_1\) maps
\(\operatorname{range}G_1\) isometrically onto \(\operatorname{range}F_l\). Hence \((W_l\cdots W_1)^\top(W_l\cdots W_1)=G_1^l\),
and \(l=L\) gives \(G_1=(M_\star^\top M_\star)^{1/L}\): the Gram matrix
\((W_l\cdots W_1)^\top(W_l\cdots W_1)=(M_\star^\top M_\star)^{l/L}\) is the same at
every balanced global minimum. For a second one \(\tilde\theta\), the map
\(W_l\cdots W_1z\mapsto\tilde W_l\cdots\tilde W_1z\) is therefore an isometry
from \(\operatorname{range}(W_l\cdots W_1)\) onto
\(\operatorname{range}(\tilde W_l\cdots\tilde W_1)\); extend it to an orthogonal
\(Q_l\) of \(\RR^{d_l}\) for \(1\leq l<L\), and put \(Q_0=I\), \(Q_L=I\). Both
sides of \(\tilde W_l=Q_lW_lQ_{l-1}^\top\) map
\(\tilde W_{l-1}\cdots\tilde W_1z=Q_{l-1}W_{l-1}\cdots W_1z\) to
\(\tilde W_l\cdots\tilde W_1z\), so they agree on
\(\operatorname{range}(\tilde W_{l-1}\cdots\tilde W_1)\), which for \(l=1\) is
all of \(\RR^{d_0}\). For \(l\geq2\),
\(\operatorname{range}(W_{l-1}\cdots W_1)=\operatorname{range}W_{l-1}
=(\ker W_l)^\perp\), and likewise for \(\tilde\theta\), so both sides vanish on
the orthogonal complement of that range. Hence
\(\tilde W_l=Q_lW_lQ_{l-1}^\top\) for every \(l\). The map
\((W_l)_l\mapsto(Q_lW_lQ_{l-1}^\top)_l\) is orthogonal and leaves \(\ell\)
invariant, so the two Hessians are orthogonally similar and have the same
largest eigenvalue.

\emph{\hyperref[prop:balanced-value]{Part~(i)}.} The factors \(W_1=D_\star^{1/L}B_\star^\top\),
\(W_l=D_\star^{1/L}\), \(W_L=A_\star D_\star^{1/L}\), padded with zeros, form
a balanced global minimum, with
\(\|W_L\cdots W_2\|_{\op}^2=\|M_\star\|_{\op}^{2(L-1)/L}\); this norm is the same at
every balanced minimum, as \(\|W_L\cdots W_2Q_1^\top\|_{\op}=\|W_L\cdots W_2\|_{\op}\).
With the convention that a zeroth power is the identity, they have
\(W_{>l}W_{>l}^\top=(M_\star M_\star^\top)^{(L-l)/L}\) and
\(W_{<l}^\top W_{<l}=(M_\star^\top M_\star)^{(l-1)/L}\) for every \(l\). Let
\(a_i\) be a left singular vector of \(M_\star\) with singular value
\(\sigma_i\). On the matrices \(Z=a_iy^\top\), the operator
\(\tfrac12\mathcal A\) of Lemma~\ref{lem:product-operator} acts as
\(y\mapsto K_iy\), where \(K_i\) is \(K_{\rm bal}\) with \(\sigma_i\) in place
of \(\sigma_1\); on the matrices with \(A_\star^\top Z=0\) only the term
\(l=L\) remains, which is a term of every \(K_i\). These subspaces span
\(\RR^{d_L\times d_0}\), every term of \(K_i\) is positive semidefinite, and
\(K_i\preceq K_1=K_{\rm bal}\). Hence
\(\lambda_{\max}(\mathcal A)=2\lambda_{\max}(K_{\rm bal})\).

\emph{\hyperref[prop:balanced-bounds]{Part~(ii)}.} Since
\((M_\star^\top M_\star)^{(l-1)/L}\preceq\sigma_1^{2(l-1)/L}I\),
\(K_{\rm bal}\preceq L\sigma_1^{2-2/L}\Sigma_x\), which gives the upper bound.
For the lower bound let \(b_1\) be a top right singular vector of \(M_\star\)
and \(x\) a unit multiple of \(\Sigma_x^{-1/2}b_1\). Then
\(\|\Sigma_x^{1/2}x\|^{2/L}\|M_\star\Sigma_x^{1/2}x\|^{2(L-1)/L}
=\sigma_1^{2-2/L}/(b_1^\top\Sigma_x^{-1}b_1)\geq\sigma_1^{2-2/L}\lambda_{\min}(\Sigma_x)\),
and Theorem~\ref{thm:deep} applies.

\emph{\hyperref[prop:balanced-flat]{Part~(iii)}.} Put
\(\bar u=\sigma_1^{2(L-1)/L}\), so that \(\bar u^{-1/(L-1)}=\sigma_1^{-2/L}\) and
\(K_{\rm bal}-\mathcal G(\bar u)=\Sigma_x^{1/2}\Delta\Sigma_x^{1/2}\) with
\[
 \Delta=\sum_{l=2}^L\Bigl(\sigma_1^{2(L-l)/L}(M_\star^\top M_\star)^{(l-1)/L}
 -\sigma_1^{-2/L}M_\star^\top M_\star\Bigr).
\]
On a right singular vector with singular value \(\sigma_i\), \(\Delta\) has the
eigenvalue
\[
 \sum_{l=2}^L\sigma_1^{-2/L}\sigma_i^{2(l-1)/L}\bigl(\sigma_1^{2(L-l+1)/L}
 -\sigma_i^{2(L-l+1)/L}\bigr)\geq0,
\]
which vanishes only for \(\sigma_i=\sigma_1\) or \(\sigma_i=0\). So
\(\Delta\succeq0\) with kernel
\(V_1\oplus\ker M_\star\), where \(V_1\) is spanned by the top right singular
vectors, and \(\lambda_{\max}(K_{\rm bal})\geq h(\bar u)\geq h(u_*)\).

Let \(S_{\rm bal}=S_{\min}\). Then \(h(\bar u)=h(u_*)\), so \(\bar u=u_*\) by
Lemma~\ref{lem:scalar}, and
\(\lambda_{\max}(K_{\rm bal})=h(u_*)=\lambda_*\). The lemma also gives a unit
top eigenvector \(x\) of \(\mathcal G(u_*)\) with \(h_x'(u_*)=0\). With
\(\xi=\Sigma_x^{1/2}x\),
\(\lambda_*\geq x^\top K_{\rm bal}x=\lambda_*+\xi^\top\Delta\xi\), so \(x\) is a top
eigenvector of \(K_{\rm bal}\) and \(\xi=p+n\) with \(p\in V_1\) and
\(n\in\ker M_\star\). The condition \(h_x'(u_*)=0\) reads
\(\|M_\star\xi\|=\sigma_1\|\xi\|\), while \(\|M_\star\xi\|=\sigma_1\|p\|\); hence
\(n=0\) and \(M_\star^\top M_\star\xi=\sigma_1^2\xi\). Then
\(N_\star x=\sigma_1^2\Sigma_xx\) and
\(\lambda_*x=\mathcal G(u_*)x=L\sigma_1^{2-2/L}\Sigma_xx\), so \(x\) is an
eigenvector of \(\Sigma_x\); it is then parallel to \(\xi\) and a top right
singular vector of \(M_\star\).

Conversely, let \(x\) be a unit top eigenvector of \(K_{\rm bal}\) with
\(\Sigma_xx=sx\) and \(M_\star^\top M_\star x=\sigma_1^2x\). Then
\(K_{\rm bal}x=L\sigma_1^{2-2/L}sx\), so
\(S_{\rm bal}=2L\sigma_1^{2-2/L}s\), which is \(2L\) times the value at
\(x\) of the function maximized in \eqref{eq:deep}; hence
\(S_{\min}\geq S_{\rm bal}\). If
\(s=\lambda_{\max}(\Sigma_x)\), a common eigenvector \(x\) of this kind is a
top eigenvector of \(K_{\rm bal}\) by
\hyperref[prop:balanced-bounds]{part~(ii)}.

\emph{Corollary~\ref{cor:balanced-one}.} For \(M_\star=w_\star^\top\),
\(\sigma_1=\|w_\star\|\) and
\((M_\star^\top M_\star)^{(l-1)/L}=\|w_\star\|^{2(l-1)/L}\hat w\hat w^\top\) for
\(l\geq2\), so
\(K_{\rm bal}=\|w_\star\|^{2-2/L}\bigl(\Sigma_x+(L-1)\Sigma_x^{1/2}\hat w\hat w^\top\Sigma_x^{1/2}\bigr)
=\mathcal G(\bar u)\). Its largest eigenvalue is at most
\(\|w_\star\|^{2-2/L}(\lambda_{\max}(\Sigma_x)+(L-1)a)\). For \(x\) a unit
multiple of \(\Sigma_x^{1/2}\hat w\), the function maximized in
\eqref{eq:deep} equals
\(\|w_\star\|^{2-2/L}(\hat w^\top\Sigma_x^2\hat w/a)^{1/L}a^{(L-1)/L}
\geq\|w_\star\|^{2-2/L}a\), because \(\hat w^\top\Sigma_x^2\hat w\geq a^2\);
hence \(S_{\min}\geq2L\|w_\star\|^{2-2/L}a\), and
\hyperref[cor:balanced-one-bound]{part~(i)} follows. If
\(\Sigma_x\hat w=s\hat w\), \(\mathcal G(u)\) has the eigenvalue
\(s\bigl(u+(L-1)u^{-1/(L-1)}\|w_\star\|^2\bigr)\) on \(\hat w\) and acts as
\(u\Sigma_x\) on the orthogonal complement, so
\[
 h(u)=\max\bigl\{u\Lambda',\ s\bigl(u+(L-1)u^{-1/(L-1)}\|w_\star\|^2\bigr)\bigr\}.
\]
The second function decreases on \((0,\bar u]\) to its minimum
\(Ls\bar u\). If \(\Lambda'\leq Ls\), \(h\) is minimal at \(\bar u\) and
\(S_{\min}=2Ls\bar u=S_{\rm bal}\). Otherwise the two functions cross at
\(u_c=\bar u\,((L-1)s/(\Lambda'-s))^{(L-1)/L}<\bar u\), where \(h\) is minimal,
and \(S_{\min}=2u_c\Lambda'\), \(S_{\rm bal}=2h(\bar u)=2\bar u\Lambda'\).

\emph{Theorem~\ref{thm:gap}.} Both \(S_{\rm bal}\) and \(S_{\min}\) are
homogeneous of degree one in \(\Sigma_x\) and of degree \(2-2/L\) in
\(M_\star\), so let \(\sigma_1=1\) and \(\lambda_{\min}(\Sigma_x)=1\). Put
\(A=M_\star^\top M_\star\), \(f(s)=\sum_{j=0}^{L-1}s^{j/L}\) with \(s^0=1\), so
that \(K_{\rm bal}=\Sigma_x^{1/2}f(A)\Sigma_x^{1/2}\), and
\(c(u)=(L-1)u^{-1/(L-1)}\). Let \(x\) be a unit top eigenvector of
\(K_{\rm bal}\), \(\xi=\Sigma_x^{1/2}x\), \(a=\|\xi\|^2\in[1,\kappa]\) and
\(t=\xi^\top A\xi/a\in[0,1]\). Since \(f\) is concave on \([0,1]\), Jensen's
inequality over the eigenvalues of \(A\) gives
\(S_{\rm bal}/2=\xi^\top f(A)\xi\leq af(t)\). In \(\mathcal G(u)\), \(x\) gives
\(x^\top\mathcal G(u)x=a(u+c(u)t)\), and a unit multiple \(y\) of
\(\Sigma_x^{-1/2}b_1\), with \(b_1\) a top right singular vector of
\(M_\star\), gives
\(y^\top\mathcal G(u)y=(u+c(u))/(b_1^\top\Sigma_x^{-1}b_1)\geq u+c(u)\). Hence
\(S_{\min}/2\geq m_a(t)=\min_u\max\{u+c(u),\,a(u+c(u)t)\}\), and since
\(m_a(t)/a\) does not increase with \(a\),
\[
 \frac{S_{\rm bal}}{S_{\min}}\leq\frac{af(t)}{m_a(t)}\leq\frac{\kappa f(t)}{m_\kappa(t)}=:r(t).
\]
If \(\kappa t\geq1\), the second function in \(m_\kappa\) dominates, so
\(m_\kappa(t)=\kappa Lt^{(L-1)/L}\), its minimum, and
\(r(t)=\frac1L\sum_jt^{(j+1-L)/L}\) decreases in \(t\). If \(\kappa t<1\), the
two functions cross once, at \(u_c\) with \(u_c^{L/(L-1)}=v=(L-1)(1-\kappa
t)/(\kappa-1)\), the first being larger to the left; \(u_c\) decreases in
\(t\), and the minimizer \(t^{(L-1)/L}\) of the second function increases.
Where \(u_c\geq1\), \(m_\kappa(t)=L\) and \(r\) increases in \(t\); where
\(u_c\leq t^{(L-1)/L}\), \(m_\kappa(t)=\kappa Lt^{(L-1)/L}\) and \(r\)
decreases. In between, \(m_\kappa(t)=u_c+c(u_c)=v^{-1/L}(v+L-1)\), and with
\(\tau=t^{1/L}\) and \(f(t)=(1-\tau^L)/(1-\tau)\),
\[
 r=\Bigl(\frac{\kappa-1}{L-1}\Bigr)^{(L-1)/L}\frac{(1-\kappa\tau^L)^{1/L}}{1-\tau}.
\]
Its logarithmic derivative \(1/(1-\tau)-\kappa\tau^{L-1}/(1-\kappa\tau^L)\)
has the sign of \(1-\kappa\tau^{L-1}\), so \(r\) is largest at
\(\tau_*=\kappa^{-1/(L-1)}\), where it equals \(R_L(\kappa)\). This point lies
in the middle range: \(u_c\geq\tau_*^{L-1}\) amounts to
\((L-1)y^L-Ly^{L-1}+1\geq0\) for \(y=\kappa^{1/(L-1)}\geq1\), true because
the left side vanishes at \(y=1\) and increases, and \(u_c\leq1\) amounts to
\(\kappa^{-1/(L-1)}\geq1-(\kappa-1)/(L-1)\), which is Bernoulli's inequality. Hence
\(S_{\rm bal}/S_{\min}\leq R_L(\kappa)\). For
\(\Sigma_x=\diag(1,\kappa)\) and \(M_\star=\diag(1,\kappa^{-L/(2L-2)})\), with
\(t_*=\tau_*^L\), \(K_{\rm bal}=\diag(L,\kappa f(t_*))\) with
\(\kappa f(t_*)=\sum_j\kappa^{1-j/(L-1)}\geq L\), so \(x=e_2\), Jensen's
inequality is an equality, \(\mathcal G(u)=\diag(u+c(u),\kappa(u+c(u)t_*))\),
and every inequality above is an equality.

With \(n=L-1\) and \(z=(\ln\kappa)/n\), the base of \(R_L(\kappa)\) is the mean
\(\mu_n\) of \(e^{kz}\), \(k=1,\dots,n\), and \(\ln R_L(\kappa)=\frac
n{n+1}\ln\mu_n\). With \(\mu_n=e^z(e^{nz}-1)/(n(e^z-1))\) for real \(n\geq1\),
the derivative of \(\ln R_L(\kappa)\) in \(n\) has the sign of
\(\ln\mu_n-(n+1)(1-z/(e^z-1))\). Since
\(\mu_n=e^{(n+1)z/2}\sinh(nz/2)/(n\sinh(z/2))\geq e^{(n+1)z/2}\) and
\(z/(e^z-1)\geq1-z/2\), this sign is positive. For \(n=1\) the base is
\(\kappa\), and as \(n\to\infty\), \(\mu_n\to(\kappa-1)/\ln\kappa\). Finally
\(\mu_n\leq\kappa\) gives \(R_L(\kappa)\leq\kappa^{(L-1)/L}\), with equality
only for \(L=2\).

\emph{Nearly balanced minima.} Let \(\theta\) be a global minimum with
\(\|W_{l+1}^\top W_{l+1}-W_lW_l^\top\|_{\op}\leq\delta\) for all \(l\). Comparing
largest eigenvalues, \(\|W_l\|_{\op}^2\) changes by at most \(\delta\) from
one layer to the next. Let \(y_0\) be a top right singular vector of \(W_1\),
\(y_l=W_ly_{l-1}\) and \(\rho_l=\|y_l\|^2/\|y_{l-1}\|^2\), so
\(\rho_1=\|W_1\|_{\op}^2\). Since \(y_{l-1}^\top W_l^\top y_l=\|y_l\|^2\),
\(\|W_l^\top y_l\|\geq\|y_l\|^2/\|y_{l-1}\|\), and
\(\|y_{l+1}\|^2=y_l^\top W_lW_l^\top y_l+y_l^\top(W_{l+1}^\top
W_{l+1}-W_lW_l^\top)y_l\geq\|y_l\|^4/\|y_{l-1}\|^2-\delta\|y_l\|^2\), that is,
\(\rho_{l+1}\geq\rho_l-\delta\). If \(\|W_1\|_{\op}^2>(L-1)\delta\), then
\(\|M_\star\|_{\op}^2\geq\|y_L\|^2=\prod_l\rho_l\geq(\|W_1\|_{\op}^2-(L-1)\delta)^L\).
Hence \(\|W_1\|_{\op}^2\leq\|M_\star\|_{\op}^{2/L}+(L-1)\delta\), and every
\(\|W_l\|_{\op}^2\leq\|M_\star\|_{\op}^{2/L}+2(L-1)\delta\). These global
minima therefore form compact sets that decrease to the set of balanced global
minima as \(\delta\to0\); the sharpness is continuous and equals
\(S_{\rm bal}\) on that set, so it tends to \(S_{\rm bal}\) uniformly. \qed

\subsection{Proof of Corollary~\ref{cor:large-steps}}
\label{app:large-steps-proof}
\emph{\hyperref[cor:large-steps-limit]{Parts~(i)} and~\hyperref[cor:large-steps-balanced]{(ii)}.}
\hyperref[cor:large-steps-limit]{Part~(i)} is Theorem~\ref{thm:gd-step-above} with
Theorem~\ref{thm:deep-lower}. The bound on the gains is then
\eqref{eq:gains}. For \(\eta<2/S_{\min}\),
Theorem~\ref{thm:gd-step-below} gives a positive-measure set of
initializations that converge to a global minimum; for \(\eta>2/S_{\rm bal}\), balanced
minima have sharpness above \(2/\eta\), as do the global minima near them by
continuity of the Hessian, and Theorem~\ref{thm:gd-step-above} applies.

\emph{\hyperref[cor:large-steps-norm]{Part~(iii)}.} The inequality holds at every global
minimum: for \(L=2\) it is the displayed inequality
\(\tfrac12\lambda_{\max}(\nabla^2\ell)\geq h(u)\) of Appendix~\ref{app:two-layer-proof},
and for one output it is \(\lambda_{\max}(K)\geq h(a_1)\) in
Appendix~\ref{app:deep-flat-proof}; neither assumes that the minimum is
flattest. With \hyperref[cor:large-steps-limit]{part~(i)} it gives \(h(\|W_L\cdots W_2\|_{\op}^2)\leq1/\eta\). \qed

\section{Protocol of the numerical illustration}
\label{app:gd-threshold-protocol}
The four networks of Section~\ref{sec:experiments} are: \(L=2\),
\(\Sigma_x=\bigl[\begin{smallmatrix}2&1\\1&2\end{smallmatrix}\bigr]\),
\(M_\star=\diag(2,1)\), hidden width 2, \(S_{\min}=19.7217\); \(L=2\),
\(\Sigma_x=Q\diag(30^{0/4},30^{1/4},\dots,30^{4/4})Q^\top\) with a random
orthogonal \(Q\), \(M_\star\) the product of Gaussian
\(3\times2\) and \(2\times5\) matrices, hidden width 3, \(S_{\min}=430.540\);
\(L=3\), the same \(\Sigma_x\), a Gaussian \(w_\star\in\RR^5\), hidden
widths 3 and 3, \(S_{\min}=102.840\); \(L=3\) with the \(\Sigma_x\) and \(M_\star\) of the
second network, hidden widths 3 and 3, \(S_{\min}=1025.70\) (random seed 3). The balanced factorization \(W_1=D_\star^{1/L}B_\star^\top\),
\(W_l=D_\star^{1/L}\), \(W_L=A_\star D_\star^{1/L}\) has sharpness 1.076, 1.359, 1.094
and 1.397 times \(S_{\min}\), and \(\|W_L\cdots W_2\|_{\op}^2\) equal to 1.18,
1.97, 1.56 and 2.32 times \(u_*\).
Gradient descent runs on
\(\tr((M-M_\star)\Sigma_x(M-M_\star)^\top)\) with step size
\(\eta=c\cdot2/S_{\min}\), \(c\in\{0.5,0.8,0.9,0.95,0.98,1.02,1.05,1.1,1.2\}\),
from 30 initializations per network and step size, with Gaussian entries of
variance \(1/d_{l-1}\) per layer and a separate seed for each step size and
depth. A run is converged when the loss falls below
\(10^{-12}\) times its initial value within \(10^5\) iterations and stays below
it for the next 2000, and diverged when it exceeds \(10^8\) times that value;
the sharpness of a converged run is the largest eigenvalue of the explicitly
formed Hessian at its last iterate, where the gradient norm is at most
\(4\times10^{-4}\) and the parameters have moved by at most
\(1.3\times10^{-5}\) of their norm over the last 2000 steps. The imbalance of a final iterate is
\(\max_l\|W_{l+1}^\top W_{l+1}-W_lW_l^\top\|_F/\|M_\star\|_F^{2/L}\); it is at
least 0.14 at every step size above \(2/S_{\rm bal}\) and at least 0.028 at
every step size tested,
and for the three networks with \(L=2\) or one output every final iterate satisfies
\(\eta\,h(\|W_L\cdots W_2\|_{\op}^2)\leq0.9940\). Below the threshold, 0--7 of the 30 runs per step size diverge,
and up to 4 have not reached the tolerance within the iteration budget; above it,
every run oscillates or diverges. The largest value of \(\eta\lambda_{\max}/2\)
over converged runs is \(0.9999\).

The small balanced initializations are \(W_l=\varepsilon Q_lQ_{l-1}^\top\) with
\(\varepsilon=0.05\) and random \(Q_l\in\RR^{d_l\times r}\) with orthonormal
columns, \(r=\rank M_\star\), so that
\(W_{l+1}^\top W_{l+1}=W_lW_l^\top=\varepsilon^2Q_lQ_l^\top\); with \(r\)
columns, only an \(r\)-dimensional subspace of each hidden layer is active,
whereas a balanced start of higher rank activates directions that the target
does not use and that decay only slowly. Ten runs per network start at each tested \(c<1\), and all
converge. At the step sizes below \(2/S_{\rm bal}\), the final sharpness is
within 1.1\% of \(S_{\rm bal}\) and the imbalance at most 0.037; above
\(2/S_{\rm bal}\), the imbalance is at least 0.14 and \(\eta\lambda_{\max}/2\)
lies between 0.974 and 0.999.

The critical input of each network is \(\xi_*=\Sigma_x^{1/2}x_*\) with \(x_*\)
the unit eigenvector of the largest eigenvalue of \(\mathcal G(u_*)\), which
is simple in the four networks, and \(g=u_*^{1/(2L-2)}\) equals 1.304, 1.978, 0.992 and 1.601. The
gains of the balanced factorization lie between \(0.979g\) and \(1.021g\),
\(0.786g\) and \(1.273g\), \(0.801g\) and \(1.118g\), and \(0.759g\) and
\(1.186g\). Over the 552 converged runs from Gaussian initializations, the
mean of \((g/\gamma_l)^2\) is at most \(0.9995\) times the sharpness relative
to \(S_{\min}\), and the gains multiply to \(g^L\) within a relative error of
\(6\times10^{-7}\).

The supplementary file \texttt{results/\allowbreak gd\_step\_threshold.json} contains the
matrices of the four networks and the outcome of every run, from both
initializations; \texttt{experiments/\allowbreak gd\_step\_threshold.py} reproduces it,
\texttt{figures/\allowbreak plot\_gd\_threshold.py} and \texttt{figures/\allowbreak plot\_gd\_gains.py}
redraw the figures from it, and \texttt{validate.sh} repeats all checks.

\vskip 0.2in
\bibliography{references}

\begin{thebibliography}{37}
\providecommand{\natexlab}[1]{#1}
\providecommand{\url}[1]{\texttt{#1}}
\expandafter\ifx\csname urlstyle\endcsname\relax
  \providecommand{\doi}[1]{doi: #1}\else
  \providecommand{\doi}{doi: \begingroup \urlstyle{rm}\Url}\fi

\bibitem[Absil et~al.(2005)Absil, Mahony, and Andrews]{absil2005convergence}
Pierre-Antoine Absil, Robert Mahony, and Ben Andrews.
\newblock Convergence of the iterates of descent methods for analytic cost
  functions.
\newblock \emph{SIAM Journal on Optimization}, 16\penalty0 (2):\penalty0
  531--547, 2005.

\bibitem[Achour et~al.(2024)Achour, Malgouyres, and
  Gerchinovitz]{achour2024loss}
El~Mehdi Achour, Fran{\c{c}}ois Malgouyres, and S{\'e}bastien Gerchinovitz.
\newblock The loss landscape of deep linear neural networks: A second-order
  analysis.
\newblock \emph{Journal of Machine Learning Research}, 25\penalty0
  (242):\penalty0 1--76, 2024.

\bibitem[Ahn et~al.(2022)Ahn, Zhang, and Sra]{ahn2022understanding}
Kwangjun Ahn, Jingzhao Zhang, and Suvrit Sra.
\newblock Understanding the unstable convergence of gradient descent.
\newblock In \emph{International Conference on Machine Learning}, 2022.

\bibitem[Andriushchenko et~al.(2023)Andriushchenko, Croce, M{\"u}ller, Hein,
  and Flammarion]{andriushchenko2023modern}
Maksym Andriushchenko, Francesco Croce, Maximilian M{\"u}ller, Matthias Hein,
  and Nicolas Flammarion.
\newblock A modern look at the relationship between sharpness and
  generalization.
\newblock In \emph{International Conference on Machine Learning}, 2023.

\bibitem[Arora et~al.(2018)Arora, Cohen, and Hazan]{arora2018optimization}
Sanjeev Arora, Nadav Cohen, and Elad Hazan.
\newblock On the optimization of deep networks: Implicit acceleration by
  overparameterization.
\newblock In \emph{International Conference on Machine Learning}, 2018.

\bibitem[Beneventano and Woodworth(2025)]{beneventano2025gradient}
Pierfrancesco Beneventano and Blake Woodworth.
\newblock Gradient descent converges linearly to flatter minima than gradient
  flow in shallow linear networks.
\newblock \emph{arXiv preprint arXiv:2501.09137}, 2025.

\bibitem[Chemnitz and Engel(2025)]{chemnitz2025characterizing}
Dennis Chemnitz and Maximilian Engel.
\newblock Characterizing dynamical stability of stochastic gradient descent in
  overparameterized learning.
\newblock \emph{Journal of Machine Learning Research}, 26\penalty0
  (134):\penalty0 1--46, 2025.

\bibitem[Cohen et~al.(2021)Cohen, Kaur, Li, Kolter, and
  Talwalkar]{cohen2021gradient}
Jeremy Cohen, Simran Kaur, Yuanzhi Li, J.~Zico Kolter, and Ameet Talwalkar.
\newblock Gradient descent on neural networks typically occurs at the edge of
  stability.
\newblock In \emph{International Conference on Learning Representations}, 2021.

\bibitem[Damian et~al.(2023)Damian, Nichani, and Lee]{damian2023self}
Alex Damian, Eshaan Nichani, and Jason~D. Lee.
\newblock Self-stabilization: The implicit bias of gradient descent at the edge
  of stability.
\newblock In \emph{International Conference on Learning Representations}, 2023.

\bibitem[Ding et~al.(2024)Ding, Drusvyatskiy, Fazel, and
  Harchaoui]{ding2024flat}
Lijun Ding, Dmitriy Drusvyatskiy, Maryam Fazel, and Zaid Harchaoui.
\newblock Flat minima generalize for low-rank matrix recovery.
\newblock \emph{Information and Inference: A Journal of the IMA}, 13\penalty0
  (2):\penalty0 iaae009, 2024.

\bibitem[Dinh et~al.(2017)Dinh, Pascanu, Bengio, and Bengio]{dinh2017sharp}
Laurent Dinh, Razvan Pascanu, Samy Bengio, and Yoshua Bengio.
\newblock Sharp minima can generalize for deep nets.
\newblock In \emph{International Conference on Machine Learning}, 2017.

\bibitem[Du et~al.(2018)Du, Hu, and Lee]{du2018algorithmic}
Simon~S. Du, Wei Hu, and Jason~D. Lee.
\newblock Algorithmic regularization in learning deep homogeneous models:
  Layers are automatically balanced.
\newblock In \emph{Advances in Neural Information Processing Systems}, 2018.

\bibitem[Gatmiry et~al.(2023)Gatmiry, Li, Ma, Reddi, Jegelka, and
  Chuang]{gatmiry2023inductive}
Khashayar Gatmiry, Zhiyuan Li, Tengyu Ma, Sashank Reddi, Stefanie Jegelka, and
  Ching-Yao Chuang.
\newblock What is the inductive bias of flatness regularization? {A} study of
  deep matrix factorization models.
\newblock In \emph{Advances in Neural Information Processing Systems}, 2023.

\bibitem[Ghosh et~al.(2025)Ghosh, Kwon, Wang, Ravishankar, and
  Qu]{ghosh2025learning}
Avrajit Ghosh, Soo~Min Kwon, Rongrong Wang, Saiprasad Ravishankar, and Qing Qu.
\newblock Learning dynamics of deep matrix factorization beyond the edge of
  stability.
\newblock In \emph{International Conference on Learning Representations}, 2025.

\bibitem[Ibayashi et~al.(2021)Ibayashi, Hamaguchi, and
  Imaizumi]{ibayashi2021minimum}
Hikaru Ibayashi, Takuo Hamaguchi, and Masaaki Imaizumi.
\newblock Minimum sharpness: Scale-invariant parameter-robustness of neural
  networks.
\newblock \emph{arXiv preprint arXiv:2106.12612}, 2021.

\bibitem[Josz(2025)]{josz2025geometry}
C{\'e}dric Josz.
\newblock On the geometry of flat minima.
\newblock \emph{arXiv preprint arXiv:2509.11386}, 2025.

\bibitem[Kamber and Parhi(2026)]{kamber2025sharpness}
An{\i}l Kamber and Rahul Parhi.
\newblock Sharpness of minima in deep matrix factorization.
\newblock In \emph{Advances in Neural Information Processing Systems}, 2026.
\newblock arXiv:2509.25783.

\bibitem[Kreisler et~al.(2023)Kreisler, Nacson, Soudry, and
  Carmon]{kreisler2023gradient}
Itai Kreisler, Mor~Shpigel Nacson, Daniel Soudry, and Yair Carmon.
\newblock Gradient descent monotonically decreases the sharpness of gradient
  flow solutions in scalar networks and beyond.
\newblock In \emph{International Conference on Machine Learning}, 2023.

\bibitem[Kwon et~al.(2021)Kwon, Kim, Park, and Choi]{kwon2021asam}
Jungmin Kwon, Jeongseop Kim, Hyunseo Park, and In~Kwon Choi.
\newblock {ASAM}: Adaptive sharpness-aware minimization for scale-invariant
  learning of deep neural networks.
\newblock In \emph{International Conference on Machine Learning}, 2021.

\bibitem[Li et~al.(2024)Li, Zhang, and He]{li2024bar}
Bingcong Li, Liang Zhang, and Niao He.
\newblock Implicit regularization of sharpness-aware minimization for
  scale-invariant problems.
\newblock In \emph{Advances in Neural Information Processing Systems}, 2024.

\bibitem[{\L}ojasiewicz(1963)]{lojasiewicz1963propriete}
Stanis{\l}aw {\L}ojasiewicz.
\newblock Une propri{\'e}t{\'e} topologique des sous-ensembles analytiques
  r{\'e}els.
\newblock In \emph{Les {\'E}quations aux D{\'e}riv{\'e}es Partielles}, pages
  87--89. {\'E}ditions du Centre National de la Recherche Scientifique, Paris,
  1963.

\bibitem[Ma and Ying(2021)]{ma2021linear}
Chao Ma and Lexing Ying.
\newblock On linear stability of {SGD} and input-smoothness of neural networks.
\newblock In \emph{Advances in Neural Information Processing Systems},
  volume~34, pages 16805--16817, 2021.

\bibitem[Marion and Chizat(2024)]{marion2024deep}
Pierre Marion and L{\'e}na{\"\i}c Chizat.
\newblock Deep linear networks for regression are implicitly regularized
  towards flat minima.
\newblock In \emph{Advances in Neural Information Processing Systems}, 2024.

\bibitem[Mulayoff and Michaeli(2020)]{mulayoff2020unique}
Rotem Mulayoff and Tomer Michaeli.
\newblock Unique properties of flat minima in deep networks.
\newblock In \emph{International Conference on Machine Learning}, 2020.

\bibitem[Mulayoff and Michaeli(2024)]{mulayoff2024exact}
Rotem Mulayoff and Tomer Michaeli.
\newblock Exact mean square linear stability analysis for {SGD}.
\newblock In \emph{Conference on Learning Theory}, 2024.

\bibitem[Mulayoff et~al.(2021)Mulayoff, Michaeli, and
  Soudry]{mulayoff2021implicit}
Rotem Mulayoff, Tomer Michaeli, and Daniel Soudry.
\newblock The implicit bias of minima stability: A view from function space.
\newblock In \emph{Advances in Neural Information Processing Systems}, 2021.

\bibitem[Nacson et~al.(2022)Nacson, Ravichandran, Srebro, and
  Soudry]{nacson2022implicit}
Mor~Shpigel Nacson, Kavya Ravichandran, Nathan Srebro, and Daniel Soudry.
\newblock Implicit bias of the step size in linear diagonal neural networks.
\newblock In \emph{International Conference on Machine Learning}, 2022.

\bibitem[Nacson et~al.(2023)Nacson, Mulayoff, Ongie, Michaeli, and
  Soudry]{nacson2023implicit}
Mor~Shpigel Nacson, Rotem Mulayoff, Greg Ongie, Tomer Michaeli, and Daniel
  Soudry.
\newblock The implicit bias of minima stability in multivariate shallow {ReLU}
  networks.
\newblock In \emph{International Conference on Learning Representations}, 2023.

\bibitem[Singh et~al.(2026)Singh, Compagnoni, and Orvieto]{singh2026hessian}
Jasraj Singh, Enea~Monzio Compagnoni, and Antonio Orvieto.
\newblock How the {Hessian}-spectrum of neural networks depends on data.
\newblock \emph{arXiv preprint arXiv:2607.13631}, 2026.
\newblock HiLD Workshop at ICML 2026.

\bibitem[Tsuzuku et~al.(2020)Tsuzuku, Sato, and
  Sugiyama]{tsuzuku2020normalized}
Yusuke Tsuzuku, Issei Sato, and Masashi Sugiyama.
\newblock Normalized flat minima: Exploring scale invariant definition of flat
  minima for neural networks using {PAC}-{B}ayesian analysis.
\newblock In \emph{International Conference on Machine Learning}, 2020.

\bibitem[Wang et~al.(2022)Wang, Chen, Zhao, and Tao]{wang2022large}
Yuqing Wang, Minshuo Chen, Tuo Zhao, and Molei Tao.
\newblock Large learning rate tames homogeneity: Convergence and balancing
  effect.
\newblock In \emph{International Conference on Learning Representations}, 2022.

\bibitem[Wang et~al.(2025)Wang, Xu, Zhao, and Tao]{wang2025good}
Yuqing Wang, Zhenghao Xu, Tuo Zhao, and Molei Tao.
\newblock Good regularity creates large learning rate implicit biases: Edge of
  stability, balancing, and catapult.
\newblock \emph{Journal of Machine Learning Research}, 26\penalty0
  (273):\penalty0 1--68, 2025.

\bibitem[Wu et~al.(2018)Wu, Ma, and E]{wu2018sgd}
Lei Wu, Chao Ma, and Weinan E.
\newblock How {SGD} selects the global minima in over-parameterized learning: A
  dynamical stability perspective.
\newblock In \emph{Advances in Neural Information Processing Systems}, 2018.

\bibitem[Xu et~al.(2026)Xu, Beneventano, Chuang, and Ziyin]{xu2026flatness}
Yizhou Xu, Pierfrancesco Beneventano, Isaac Chuang, and Liu Ziyin.
\newblock Does {SGD} seek flatness or sharpness? {A}n exactly solvable model.
\newblock \emph{arXiv preprint arXiv:2602.05065}, 2026.

\bibitem[Yoo et~al.(2025)Yoo, Song, and Yun]{yoo2025understanding}
Geonhui Yoo, Minhak Song, and Chulhee Yun.
\newblock Understanding sharpness dynamics in {NN} training with a minimalist
  example: The effects of dataset difficulty, depth, stochasticity, and more.
\newblock In \emph{International Conference on Machine Learning}, 2025.

\bibitem[Yuan and Parrilo(2021)]{yuan2021semidefinite}
Chenyang Yuan and Pablo~A. Parrilo.
\newblock Semidefinite relaxations of products of nonnegative forms on the
  sphere.
\newblock \emph{arXiv preprint arXiv:2102.13220}, 2021.

\bibitem[Zhu et~al.(2023)Zhu, Wang, Wang, Zhou, and Ge]{zhu2023understanding}
Xingyu Zhu, Zixuan Wang, Xiang Wang, Mo~Zhou, and Rong Ge.
\newblock Understanding edge-of-stability training dynamics with a minimalist
  example.
\newblock In \emph{International Conference on Learning Representations}, 2023.

\end{thebibliography}

\end{document}